\documentclass[11pt]{article}
\usepackage[letterpaper,margin=1in]{geometry}
\usepackage[T1]{fontenc}
\usepackage{lmodern,microtype}
\usepackage{amsmath,amssymb,amsthm,mathtools,mathrsfs}

\IfFileExists{stmaryrd.sty}{
  \usepackage{stmaryrd}
}{
  \DeclareSymbolFont{jumpSymbols}{U}{txsyc}{m}{n}
  \DeclareSymbolFont{jumpLargeSymbols}{U}{txexa}{m}{n}
  \DeclareMathDelimiter{\llbracket}{\mathopen}{jumpSymbols}{126}{jumpLargeSymbols}{18}
  \DeclareMathDelimiter{\rrbracket}{\mathclose}{jumpSymbols}{127}{jumpLargeSymbols}{19}
}

\usepackage{graphicx}
\usepackage{color}
\usepackage{pdflscape,caption}
\usepackage{booktabs,array,enumitem}
\usepackage[
    colorlinks=true,
    linkcolor=blue,
    citecolor=blue,
    urlcolor=blue
]{hyperref}
\usepackage[numbers,sort&compress]{natbib}
\usepackage{bookmark}
\numberwithin{equation}{section}
\newtheorem{theorem}{Theorem}[section]
\newtheorem{lemma}[theorem]{Lemma}
\newtheorem{proposition}[theorem]{Proposition}

\theoremstyle{definition}

\theoremstyle{remark}
\newtheorem{remark}[theorem]{Remark}
\newcommand{\Vh}{V_h^1}
\newcommand{\Vzero}{V_h^0}
\newcommand{\Idop}{\mathcal I}
\newcommand{\Pk}[1]{\Pi_{#1}}
\newcommand{\Pzero}{\Pk{0}}
\newcommand{\Pone}{\Pk{1}}
\newcommand{\Pperp}{\Pk{\perp}}
\newcommand{\Ph}{\Pk{\mathrm G}}
\newcommand{\PG}[1]{\Pi_{\mathrm G,#1}}
\newcommand{\Pstar}[1]{\Pi_{\star,#1}}
\newcommand{\F}{\mathcal F}
\newcommand{\Fh}{\mathcal F_h}
\newcommand{\Fzero}{\mathcal F_{h,0}}
\newcommand{\Dh}{\mathcal D_h}
\newcommand{\Dtime}{\mathcal D_\tau}
\newcommand{\Lh}{\mathcal L_h}
\newcommand{\Lcoeff}[1]{\mathcal L_{h,#1}}
\newcommand{\Ls}{\mathcal L_h^{\mathrm s}}
\newcommand{\Rred}{\widetilde{\mathcal R}_h}
\newcommand{\Rsamp}{\mathcal R_h^{\mathrm s}}
\newcommand{\Rredsamp}{\widetilde{\mathcal R}_h^{\mathrm s}}
\newcommand{\Kh}{\mathcal K_h}
\newcommand{\Eh}{\mathcal E_h}
\newcommand{\Lhn}{\mathcal L_{h,n}}
\newcommand{\Qhn}{\mathcal Q_{h,n}}
\newcommand{\Rhn}{\widetilde{\mathcal R}_{h,n}}
\newcommand{\Tstage}{\mathcal T_{h,\tau}}
\newcommand{\Ghn}{\mathcal G_{h,n}}
\newcommand{\norm}[1]{\left\|#1\right\|}
\newcommand{\abs}[1]{\left|#1\right|}

\newcommand{\jumpip}[2]{\left[#1,#2\right]_\alpha}
\newcommand{\jumpnorm}[1]{\left\llbracket#1\right\rrbracket_\alpha}

\newcommand{\Gamh}{\Gamma_h}
\newcommand{\Omh}{\Omega_h}

\setlist[itemize]{leftmargin=1.6em,itemsep=2pt,topsep=4pt}
\setlist[enumerate]{leftmargin=1.8em,itemsep=3pt,topsep=4pt}
\allowdisplaybreaks[2]
\bookmarksetup{depth=3,numbered}

\title{Optimal Error Estimates for a Second-Order RKDG Method with Stage-Dependent Polynomial Spaces: Variable-Coefficient Linear Advection and Nonlinear Scalar Conservation Laws}
\author{
  Benjamin Atawiah\thanks{Department of Mathematics, The University of Alabama,
  Tuscaloosa, AL 35487, USA.\newline
  Email: \href{mailto:batawiah@crimson.ua.edu}{\texttt{batawiah@crimson.ua.edu}}.
  ORCID: \href{https://orcid.org/0009-0007-4279-7803}{0009-0007-4279-7803}.}
  \and
  Zheng Sun\thanks{Corresponding author. Department of Mathematics,
  The University of Alabama, Tuscaloosa, AL 35487, USA.\newline
  Email: \href{mailto:zsun30@ua.edu}{\texttt{zsun30@ua.edu}}.
  ORCID: \href{https://orcid.org/0000-0003-3763-3015}{0000-0003-3763-3015}.}
}
\date{}

\begin{document}
\maketitle
\vspace{-2em}
\setlength{\abovedisplayskip}{9pt plus 2pt minus 3pt}
\setlength{\belowdisplayskip}{9pt plus 2pt minus 3pt}
\setlength{\belowdisplayshortskip}{5pt plus 2pt minus 2pt}

\begin{abstract}
We establish optimal $L^2$ error estimates for a second-order
Runge--Kutta discontinuous Galerkin (RKDG) method with
stage-dependent polynomial spaces. We consider variable-coefficient
linear advection and nonlinear scalar conservation laws in one
space dimension. The method uses piecewise linear approximations
in space and the explicit midpoint rule in time.
Compared with the classical RKDG method, it reduces the polynomial
degree of the inner-stage DG operator by one, using piecewise
constants to approximate the flux divergence at this stage.
For smooth periodic solutions on quasi-uniform meshes, we prove
an $O(h^2+\tau^2)$ error bound under a sufficiently small
hyperbolic CFL condition. The analysis permits finitely many
isolated zeros of the characteristic speed, with or without
a change of sign.
The main ingredients are a variable-coefficient stability
estimate and a stage-matching reference approximation constructed
from a fixed, flux-compatible spatial projection.
In the nonlinear case, a contraction argument establishes that
the stage-matching approximation is well defined, and a
flux-increment estimate controls the temporal variation of
the reference error.
Numerical experiments for variable-coefficient advection,
Burgers' equation, and the Buckley--Leverett equation on uniform
and nonuniform meshes support the predicted second-order convergence.
\end{abstract}



\begingroup
\setlength{\emergencystretch}{1em}

\section{Introduction}
\label{sec:introduction}

In this paper, we establish optimal $L^2$ error estimates for a
second-order Runge--Kutta discontinuous Galerkin (RKDG) method with
stage-dependent polynomial spaces (sdRKDG).
Specifically, we consider the explicit midpoint rule with
a piecewise linear approximation to the solution. The method
reduces the polynomial degree of the DG operator from one to zero
at the inner stage while retaining the full piecewise linear DG
operator in the final update. This particular scheme belongs to
Class~A of the sdRKDG methods introduced in~\cite{CSX2025}.
We extend the error analysis of Sun~\cite{Sun2025} for
constant-coefficient linear advection to the following
one-dimensional problems
\begin{equation}
 \begin{cases}
  u_t+\partial_x\bigl(a(x)u\bigr)=0,\\
  u(x,0)=u_0(x),
 \end{cases}
 \qquad\text{and}\qquad
 \begin{cases}
  u_t+\partial_x f(u)=0,\\
  u(x,0)=u_0(x),
 \end{cases}
 \label{eq:intro-problems}
\end{equation}
on a periodic interval $\Omega$. For smooth solutions on a fixed
time interval $[0,T]$, we show that this degree reduction preserves
optimal second-order accuracy under an appropriate
hyperbolic Courant--Friedrichs--Lewy (CFL)
condition. The analysis allows finitely many isolated sonic points,
where the characteristic speed $a(x)$ or $f'(u)$ vanishes.

Reed and Hill~\cite{RH1973} introduced the discontinuous Galerkin
(DG) method for the neutron transport equation, and Lesaint and
Raviart~\cite{LR1974} provided an early error analysis.
Cockburn et al. combined DG spatial discretizations with explicit
Runge--Kutta time integration to develop the RKDG framework for
hyperbolic conservation laws~\cite{CS1989,CS1991,CLS1989,CHS1990,CS1998}. For reviews
of subsequent developments, we refer to~\cite{CS2001,Shu2014}.

The convergence rate of DG methods depends on the mesh geometry and
the numerical flux as well as the polynomial degree $k$. On general
meshes, the $L^2$ error estimate of order $k+1/2$~\cite{JP1986}
can be sharp~\cite{Peterson1991}. Richter~\cite{Richter1988} proved
convergence of order $k+1$ on semiuniform triangulations. Optimal
estimates were subsequently obtained on special simplex meshes for
transport--reaction equations with constant or variable
velocities~\cite{CDG2008,CDGQ2010}. When the numerical flux involves
both traces, optimal estimates often require projections that couple
neighboring elements. Meng, Shu, and Wu~\cite{MSW2016} constructed
global projections for upwind-biased DG methods and proved optimal
estimates for linear hyperbolic equations, including fully discrete
estimates with third-order Runge--Kutta time integration. Related
projection techniques were used to study superconvergence for
upwind-biased DG methods~\cite{CLYZ2017} and to analyze local DG
methods for convection--diffusion equations~\cite{CMZ2017}. Sun and
Xing~\cite{SX2023} used an energy analysis of generalized
Gauss--Radau projections to derive optimal upwind-biased DG
estimates on special simplex meshes. For nonlinear scalar
conservation laws, Li, Zhang, Meng, Wu, and Zhang~\cite{LZMWZ2020}
introduced generalized local Lax--Friedrichs (GLLF) fluxes with two
fixed weights. They obtained optimal semidiscrete error estimates by
constructing a piecewise-global projection that commutes with time
differentiation.

Fully discrete error estimates also require control of the error
over a full Runge--Kutta step. For linear equations, Xu, Zhang, Shu,
and Wang~\cite{XZSW2019} established $L^2$ stability of RKDG schemes
by a matrix-transferring argument. For related energy analyses of
explicit Runge--Kutta methods, see~\cite{burman2010explicit,SS2019}. Further results include error
estimates for fourth-order RKDG methods~\cite{XSZ2020}, fully
discrete superconvergence~\cite{XMSZ2020}, and stability and optimal
error estimates on two-dimensional rectangular meshes~\cite{XZ2025}.
Sun and Shu~\cite{SS2020linear} developed an abstract framework for
the error analysis of stable and consistent RKDG discretizations of
linear time-dependent equations. For nonlinear problems, Zhang and
Shu analyzed RKDG methods with second-order time integration for
smooth solutions of scalar conservation laws~\cite{ZS2004} and
symmetrizable systems~\cite{ZS2006}. Their analyses admit a standard
CFL condition for piecewise linear approximations but require a
stronger restriction for higher polynomial degrees (see also~\cite{burman2010explicit} for linear systems). Subsequent work
treated third-order time integration for scalar conservation
laws~\cite{ZS2010} and symmetrizable systems~\cite{LSZ2015}. For
smooth scalar solutions with and without sonic points, Ai, Xu, Shu,
and Zhang~\cite{AXSZ2022} obtained fourth-order accuracy in time and
optimal or quasi-optimal accuracy in space depending on the
numerical flux. Their analysis highlights the role of the relative
upwind effect near sonic points.

Sonic points complicate the analysis because the numerical
dissipation may vanish with the characteristic speed. The nonlinear
superconvergence analysis in~\cite{MSZW2012} assumes that the speed
is bounded away from zero, whereas Cao, Shu, and
Zhang~\cite{CSZ2017} studied superconvergence for degenerate
variable coefficients. For a linear hyperbolic problem with
finitely many zeros of the coefficient, Li, Zhang, Meng, and
Wu~\cite{LZMW2019} proved optimal semidiscrete $L^2$ error estimates
using a piecewise-global projection adapted to the sign intervals of
the coefficient. Liu, Wu, and Meng~\cite{LWM2020} extended this
approach to two-dimensional Cartesian meshes using tensor-product
projections. When the coefficient also depends on time, the sign
intervals may change as the zeros move. Xu, Meng, Shu, and
Zhang~\cite{XMSZ2025} addressed this difficulty using a purely
upwind flux and a time-dependent hybrid projection.

The preceding fully discrete analyses primarily concern RKDG methods
that use the same spatial operator at every stage. More recent
methods allow the spatial discretization to vary between stages to
reduce the computational cost. The idea relates to the perturbed
Runge--Kutta methods, in which less accurate intermediate
computations can preserve the order of the full
step~\cite{Grant2022}. Chen, Sun, and Xing~\cite{CSX2024} developed
a compact RKDG method that uses local projected derivatives at the
inner stages and the usual DG operator in the final update. They
subsequently introduced sdRKDG methods~\cite{CSX2025}, which combine
DG operators of degrees $k$ and $k-1$ within a time step. Their work
includes a Fourier analysis of stability and accuracy for
constant-coefficient linear advection and numerical tests for
nonlinear conservation laws. Atawiah and
Sun~\cite{atawiah2026filtered} also used Fourier analysis to study
filtered RKDG and filtered compact RKDG methods in the second-order
case.

Energy analyses involving different spatial operators include the
work of Xu, Shu, and Zhang~\cite{XSZ2024} on stage-dependent
numerical flux parameters for constant-coefficient linear equations
and that of Sun and Shu~\cite{SS2017LW} on Lax--Wendroff DG methods.
For a Class~A sdRKDG formulation, Sun~\cite{Sun2025} proved that
reducing the degree of all inner-stage operators by one preserves
the stability type and optimal accuracy of the corresponding RKDG
method for constant-coefficient linear advection. The proof uses a
time-step-dependent reference approximation adapted to the reduced
operators.

For Burgers' equation with sonic points, Chen, Sun, and
Xing~\cite{CSX2025} observed optimal convergence for the Class~A
schemes and a loss of half an order in $L^2$ for the Class~B
schemes in their tests with the Godunov flux.
Similar behaviors were also observed in tests of linear advection with degenerate variable
coefficients. These observations motivate our study of the
conditions on the numerical flux and the time step under which
the Class~A midpoint scheme achieves second-order convergence
in $L^2$ even when the characteristic speed vanishes.

In this paper, we focus on the second-order sdRKDG method based on
the explicit midpoint rule for nonlinear scalar
conservation laws and linear conservation laws with variable
coefficients, including problems with sonic points. Let $\Fh$ denote the
$\mathbb P^1$ DG operator for either problem
in~\eqref{eq:intro-problems}, and let $\Pzero$ be the cellwise $L^2$
projection onto piecewise constants. With time step $\tau$, the
scheme takes the form
\begin{subequations}
 \begin{align}
  u_h^{n,1}&=u_h^n+\frac{\tau}{2}\Pzero\Fh(u_h^n),\\
  u_h^{n+1}&=u_h^n+\tau\Fh(u_h^{n,1}).
 \end{align}
 \label{eq:intro-method}
\end{subequations}
The projection $\Pzero$ retains only the cell averages of $\mathcal F_h(u_h^n)$. Thus the inner stage updates
the cell averages of the numerical solution and leaves its cellwise
slopes unchanged. We use generalized local
Lax--Friedrichs (GLLF) fluxes and their linear counterparts
with fixed weights $(\mu,\vartheta)$ satisfying $\mu>|\vartheta|$.
Under the assumptions of Theorems~\ref{thm:linear-error}
and~\ref{thm:nonlinear-error}, we prove
\begin{equation}
 \max_{0\le n\tau\le T}
 \|u(t_n)-u_h^n\|_{L^2(\Omega)}
 \le C(h^2+\tau^2),
 \qquad h\le h_0,\quad \frac{\tau}{h}\le\lambda_0,
 \label{eq:intro-error}
\end{equation}
where $t_n=n\tau$, $h$ is the maximum cell width on a quasi-uniform
mesh, and the constants $C,h_0,\lambda_0>0$ are independent of $h$ and
$\tau$. The estimates allow both sign-changing and sign-preserving
zeros and require no positive lower bound on the magnitude of the
characteristic speed or on the numerical viscosity.

The main analytical difficulty arises from the interaction between
the stage-dependent spatial discretization and the nonlinear volume
flux. To the best of our knowledge, this challenge has rarely been
addressed in the fully discrete error analysis of RKDG methods.
Since the two stages of~\eqref{eq:intro-method} use different
spatial operators, conventional method-of-lines arguments based on
a single semidiscrete DG operator do not apply directly. For
constant-coefficient linear advection and piecewise linear $v_h$,
the term $\Fh(v_h)-\Pzero\Fh(v_h)$ omitted at the inner stage
depends only on the interface jumps of $v_h$. For a nonlinear flux,
however, $\partial_x f(v_h)=f'(v_h)\partial_x v_h$ can vary within
a cell even when $v_h$ is continuous. The inner-stage projection
can therefore discard a volume contribution
even when all interface jumps vanish. A similar difficulty arises
for variable-coefficient linear advection. The possible degeneracy
of numerical dissipation near sonic points further complicates the
analysis.

The key idea is to construct the reference approximation by
working backward from the intermediate stage. Let
$u^n=u(\cdot,t_n)$ and let $\Ph$ denote the fixed
flux-compatible spatial projection of~\cite{LZMW2019,LZMWZ2020}.
We define the reference approximation $W^n$ to $u^n$ by
\begin{equation}
 W^n+\frac{\tau}{2}\Pzero\Fh(W^n)
 =\Ph\left(u^n+\frac{\tau}{2}u_t^n\right).
 \label{eq:intro-matching}
\end{equation}
The right-hand side is the spatial projection of the
explicit midpoint stage starting from $u^n$.
This choice of $W^n$ eliminates the inner-stage mismatch
exactly and allows us to exploit the cell-average and
interface conditions of $\Ph$ when estimating the error
in the final update.
The implicit relation~\eqref{eq:intro-matching} is used
only in the analysis, and the numerical method remains explicit.

For nonlinear conservation laws, we establish local existence
and uniqueness of $W^n$ by a contraction argument
and prove that $\|W^n-u^n\|_{L^2}\le Ch^2$.
A key observation is that although
the characteristic speed $f'(u)$ varies in time, its zeros and
sign intervals remain fixed as long as the solution is smooth
(Lemma~\ref{lem:sonic}). This allows us to use the same spatial
projection at every time level. Since the increment of the
reference error $W^n-u^n$ enters the error equation without a factor of
$\tau$, we need to bound it by $O(\tau h^2)$ in $L^2$.
In the linear case, we obtain this bound by applying the
approximation estimate to $u^{n+1}-u^n$. For nonlinear conservation
laws, this argument fails because the map $u^n\mapsto W^n$
in~\eqref{eq:intro-matching} is generally nonlinear even with
$\Ph$ fixed. We establish the increment bound by directly comparing the numerical
fluxes at consecutive time levels, without differentiating
the nonsmooth local wave speed.

With the reference approximation established, it remains to
control the growth of the numerical error over successive time
steps. By linearizing both stages about the same state $u^n$,
we recover the one-step operator for the variable-coefficient
linear advection equation with coefficient $f'(u^n)$. Since $f'(u^n)$ is uniformly bounded in
$W^{1,\infty}(\Omega)$, the stability estimate in
Theorem~\ref{thm:stability} applies uniformly in $n$. Combining this stability estimate
with the approximation estimates and bounds on the nonlinear
remainders yields~\eqref{eq:intro-error}.

Numerical experiments for variable-coefficient advection, Burgers'
equation, and the Buckley--Leverett equation support the predicted
second-order convergence in $L^2$ on uniform meshes and on nonuniform
meshes with alternating cell widths. The tests include sign-changing
characteristic speeds, and the exact solutions remain smooth up to
the chosen final times.

Section~\ref{sec:prelim} introduces the notation, collects standard
estimates, and recalls the piecewise-global projection used in both
error analyses. Section~\ref{sec:linear} establishes stability and
optimal error estimates for variable-coefficient linear advection.
Section~\ref{sec:nonlinear} extends the error analysis to nonlinear
scalar conservation laws. Section~\ref{sec:numerical} presents the
numerical experiments, and Section~\ref{sec:conclusion} concludes
the paper. Appendix~\ref{app:flux} contains the proofs of the local
numerical-flux estimates.

\endgroup

\section{Notation and preliminaries}
\label{sec:prelim}

\subsection{Notation}
\label{sec:standard-estimates}

Let $\Omh=\{I_j\}_{j=1}^N$ be a quasi-uniform partition of the
periodic domain $\Omega=(0,L)$, with $I_j=(x_{j-1/2},x_{j+1/2})$.
Let $x_j$ be the midpoint of $I_j$, $h_j=x_{j+1/2}-x_{j-1/2}$,
and $h=\max_j h_j$. We assume that
\begin{equation}
 \nu h\le h_j\le h,\qquad 1\le j\le N,
 \label{eq:mesh}
\end{equation}
where $0<\nu\le1$ is independent of $h$. All cell indices are
understood modulo $N$. We write $\sum_j$ for $\sum_{j=1}^N$
and take spatial derivatives of broken functions cellwise.

We denote by $H^m(\Omh)$ the broken Sobolev space with norm and
seminorm
\begin{equation}
 \norm{v}_{H^m(\Omh)}^2
 =\sum_{j=1}^N \norm{v}_{H^m(I_j)}^2,
 \qquad
 \abs{v}_{H^m(\Omh)}^2
 =\sum_{j=1}^N \abs{v}_{H^m(I_j)}^2.
 \label{eq:broken-sobolev}
\end{equation}
We write $H^m=H^m(\Omega)$ and denote the $L^2(\Omega)$ inner
product and norm by $(\cdot,\cdot)$ and $\norm{\cdot}$,
respectively. For $k=0,1$, let $\Pk{k}$ be the cellwise $L^2$
projection onto
\begin{equation}
 V_h^k=\{v\in L^2(\Omega):v|_{I_j}\in\mathbb P^k(I_j),
             \ 1\le j\le N\}.
 \label{eq:dg-spaces}
\end{equation}
Let $\Idop$ denote the identity on the space under consideration.
On $\Vh$, set $\Pperp=\Idop-\Pzero$. We write $\norm{\cdot}_{\Vh\to\Vh}$
for the operator norm induced by the $L^2$ norm.

Let $\Gamh=\{x_{j+1/2}\}_{j=1}^N$ be the set of mesh interfaces.
At $x_{j+1/2}$, we denote the left and right traces of $v$ by
$v^-_{j+1/2}$ and $v^+_{j+1/2}$, respectively. At a single
interface we may omit the index and write $[v]=v^+-v^-$ and
$\{v\}=(v^-+v^+)/2$. For $z\in H^1(\Omh)$, set
\begin{equation}
 \norm{z}_{\Gamh}^2
 =\sum_j\bigl(\abs{z^-_{j+\frac{1}{2}}}^2+\abs{z^+_{j+\frac{1}{2}}}^2\bigr),
 \qquad
 \norm{z}_{*,h}^2=\norm{z}^2+h\norm{z}_{\Gamh}^2.
 \label{eq:norm-star}
\end{equation}
For nonnegative interface weights $\alpha=(\alpha_{j+1/2})_{j=1}^N$
and $w,v\in H^1(\Omh)$, define the weighted jump bilinear form and
the associated seminorm by
\begin{equation}
 \jumpip{w}{v}
 =\sum_j\alpha_{j+\frac{1}{2}}[w]_{j+\frac{1}{2}}[v]_{j+\frac{1}{2}},
 \qquad
 \jumpnorm{w}=\jumpip{w}{w}^{\frac{1}{2}}.
 \label{eq:dissipation}
\end{equation}
The Cauchy--Schwarz and triangle inequalities give
\begin{equation}
 |\jumpip{w}{v}|\le\jumpnorm{w}\jumpnorm{v},\qquad
 \jumpnorm{w+v}\le\jumpnorm{w}+\jumpnorm{v}.
 \label{eq:jump-inequalities}
\end{equation}

For a fixed time step $\tau>0$, let $t_n=n\tau$ and write
$u^n=u(\cdot,t_n)$ and $u_t^n=u_t(\cdot,t_n)$, with the same
convention for higher derivatives. For a smooth exact solution $u$, define
\begin{equation}
 M_T=\sup_{0\le t\le T}
 \left(\norm{u(t)}_{H^2}+\norm{u_t(t)}_{H^2}
       +\norm{u_{tt}(t)}_{H^2}+\norm{u_{ttt}(t)}\right).
 \label{eq:regularity}
\end{equation}
\subsection{Several standard estimates}
Throughout the analysis, we assume exact spatial integration and
$\tau,h\le1$. The generic constant $C$ may depend on
$T$, $\nu$, the flux parameters, and the stated regularity bounds,
but is independent of $h$, $\tau$, and $n$.

The next two lemmas follow from standard inverse, trace, and
approximation estimates. The flux-difference bound
\eqref{eq:flux-difference} follows directly from~\eqref{eq:mesh}.

\begin{lemma}[Inverse, cell-average, and flux-difference estimates]
\label{lem:standard}
For $v_h\in\Vh$,
\begin{equation}
 \norm{(v_h)_x}\le Ch^{-1}\norm{v_h},\qquad
 \norm{v_h}_{\Gamh}+\norm{v_h}_{L^\infty}
 \le Ch^{-\frac{1}{2}}\norm{v_h},\qquad
 \norm{v_h}_{*,h}\le C\norm{v_h}.
 \label{eq:inverse}
\end{equation}
For $z\in H^1(\Omh)$,
\begin{equation}
 \norm{(\Idop-\Pzero)z}_{*,h}\le Ch\abs{z}_{H^1(\Omh)},\qquad
 \norm{(\Idop-\Pzero)z}_{L^\infty}
 \le Ch^{\frac{1}{2}}\abs{z}_{H^1(\Omh)}.
 \label{eq:P0-estimate}
\end{equation}
For interface data $F=(F_{j+1/2})_{j=1}^N$, define
$\Dh F\in V_h^0$ by
$(\Dh F)|_{I_j}=-(F_{j+1/2}-F_{j-1/2})/h_j$.
Then
\begin{equation}
 \norm{\Dh F}\le Ch^{-\frac{1}{2}}\norm{F}_{\ell^2(\Gamh)},
 \qquad
 \norm{F}_{\ell^2(\Gamh)}^2=\sum_j\abs{F_{j+\frac{1}{2}}}^2.
 \label{eq:flux-difference}
\end{equation}
\end{lemma}

\begin{lemma}[Local $L^2$ approximation]
\label{lem:local-projection}
For $z\in H^2(\Omh)$,
\begin{equation}
 \norm{z-\Pone z}_{*,h}\le Ch^2\norm{z}_{H^2(\Omh)},\qquad
 \norm{z-\Pone z}_{L^\infty}
 \le Ch^{\frac{3}{2}}\norm{z}_{H^2(\Omh)}.
 \label{eq:prelim-local-projection}
\end{equation}
\end{lemma}

The following lemma gives an abstract inner-product formulation of
the RK2 energy identity in~\cite[Proposition~3.2, equation~(3.2)]{Sun2025}.
It follows by expanding
$\norm{\mathcal Rw}^2$ and collecting the mixed terms using
$\mathcal S=\mathcal L+\mathcal L^*$.

\begin{lemma}[RK2 energy identity]
\label{lem:RK-energy}
Let $\mathcal L$ be a linear operator on a real finite-dimensional
inner-product space and $\mathcal L^*$ its adjoint. Set
$\mathcal R=\Idop+\tau\mathcal L+\tau^2\mathcal L^2/2$ and
$\mathcal S=\mathcal L+\mathcal L^*$. Then for every $w$ in this space,
\begin{equation}
 \begin{split}
 \norm{\mathcal Rw}^2
 ={}&\norm{w}^2+\tau(\mathcal Sw,w)
       +\tau^2(\mathcal Sw,\mathcal Lw) +\frac{\tau^3}{2}(\mathcal S\mathcal Lw,\mathcal Lw)
       +\frac{\tau^4}{4}\norm{\mathcal L^2w}^2.
 \end{split}
 \label{eq:RK-energy-appendix}
\end{equation}
\end{lemma}

\begin{lemma}[Discrete Gronwall estimate]
\label{lem:gronwall}
Let $\{y_n\}_{n\ge0}$ be a nonnegative sequence satisfying
\begin{equation}
 y_{n+1}\le(1+C\tau)y_n+C\tau B,\qquad n\ge0,
 \label{eq:gronwall-recurrence}
\end{equation}
for fixed constants $C,B\ge0$. Then
\begin{equation}
 y_n\le e^{Ct_n}(y_0+Ct_nB).
 \label{eq:gronwall-bound}
\end{equation}
\end{lemma}

\subsection{The flux-compatible piecewise-global projection}
\label{sec:projection}

We recall the piecewise-global projection introduced by Li, Zhang,
Meng, and Wu~\cite{LZMW2019}, with the GLLF weights of Li
et al.~\cite[equation~(3.1)]{LZMWZ2020}. In the piecewise linear
case, the projection preserves cell averages and determines the
slopes through interface conditions. These conditions make the numerical
flux~\eqref{eq:projection-flux} of the projection error vanish at
every interface except possibly the left endpoints of cells where
the wave speed changes from negative to positive.
In the following, $a\in W^{1,\infty}_{\rm per}(\Omega)$ is a periodic wave speed,
and $\vartheta$ and $\mu$ are given flux parameters satisfying
$\mu>|\vartheta|$.

\paragraph{Construction.}
Assume that $a$ has finitely many isolated zeros, or possibly none.
Represent each zero by $s\in(0,L]$ and assign it to $I_j$ if
$x_{j-1/2}<s\le x_{j+1/2}$. Take $h$ sufficiently small that
no two distinct zeros are assigned to the same or adjacent cells.

Suppose first that $a$ changes sign. By periodicity, $a$ changes
sign an even number of times, say $2M$. The $M$ changes from
negative to positive (expansions) alternate with the $M$ changes
from positive to negative (compressions). Let $\beta_r$ and
$\gamma_r$ denote the cell indices of the $r$th expansion and
the subsequent compression, respectively. Extending the cell
indices periodically, we have
\begin{equation}
 \beta_r<\gamma_r<\beta_{r+1},\qquad 1\le r\le M,
 \qquad \beta_{M+1}=\beta_1+N.
 \label{eq:sign-index-order}
\end{equation}
The sign changes determine the index sets
\begin{equation}
 \mathbb I_r^+=\{\beta_r,\ldots,\gamma_r-1\},\qquad
 \mathbb I_r^-=\{\gamma_r+1,\ldots,\beta_{r+1}-1\}.
 \label{eq:sign-blocks}
\end{equation}
We impose the weighted conditions at the right endpoints of
$I_j$ for $j\in\mathbb I_r^+$ and at the left endpoints for
$j\in\mathbb I_r^-$. On each compression cell $I_{\gamma_r}$,
we match the right endpoint value. For $z\in H^2(\Omh)$, we define
$\Ph z=\PG{a}z\in\Vh$ by requiring that $\eta=z-\Ph z$ satisfy
\begin{subequations}
\begin{align}
 \int_{I_j}\eta\,\mathrm{d}x&=0, &&1\le j\le N,
 \label{eq:mean-preservation}\\
 \eta^-_{\gamma_r+\frac{1}{2}}&=0, &&1\le r\le M,
 \label{eq:compression-anchor}\\
 \left(\frac{1}{2}+\vartheta+\mu\right)\eta^-_{j+\frac{1}{2}}
 +\left(\frac{1}{2}-\vartheta-\mu\right)\eta^+_{j+\frac{1}{2}}
 &=0, &&j\in\mathbb I_r^+,
 \label{eq:positive-weight}\\
 \left(\frac{1}{2}+\vartheta-\mu\right)\eta^-_{j-\frac{1}{2}}
 +\left(\frac{1}{2}-\vartheta+\mu\right)\eta^+_{j-\frac{1}{2}}
 &=0, &&j\in\mathbb I_r^-.
 \label{eq:negative-weight}
\end{align}
\end{subequations}
If $a$ does not change sign, we impose \eqref{eq:mean-preservation}
on every cell and use \eqref{eq:positive-weight} at every interface
for $a\ge0$ or \eqref{eq:negative-weight} for $a\le0$, as in~\cite[Remark~3.3 and Appendix~B]{LZMW2019}
and~\cite[Remark~3.1]{LZMWZ2020}.
In either case, a sign-preserving zero does not split a sign interval.
At such a zero on an interface, the common sign on the two sides
determines the weights.

\begin{proposition}[Properties of the piecewise-global projection]
\label{prop:projection}
Under the above assumptions, $\Ph$ is a well-defined linear projection.
For every $z\in H^2(\Omh)$,
\begin{align}
 \norm{(\Idop-\Ph)z}_{*,h}
 &\le Ch^2\norm{z}_{H^2(\Omh)},
 \label{eq:projection-estimate}\\
 \norm{(\Idop-\Ph)z}_{L^\infty}
 &\le Ch^{\frac{3}{2}}\norm{z}_{H^2(\Omh)},
 \label{eq:projection-infty}\\
 \norm{\Lcoeff{a}(\Idop-\Ph)z}
 &\le Ch^2\norm{z}_{H^2(\Omh)}.
 \label{eq:projection-residual}
\end{align}
Here $\Lcoeff{a}$ is the linear DG operator defined
in~\eqref{eq:linear-DG}. With the mesh and flux parameters fixed,
 $\Ph$ depends on $a$ only
through its sign partition. Thus $\Ph$ commutes with time
differentiation whenever this partition remains fixed. The estimates
are uniform for such coefficients with bounded $W^{1,\infty}$ norm.
\end{proposition}

For existence, uniqueness, and~\eqref{eq:projection-estimate},
see~\cite[Lemmas~3.1 and~3.3]{LZMW2019}
and~\cite[Lemma~3.2]{LZMWZ2020}. To obtain~\eqref{eq:projection-infty}, apply the inverse
inequality~\eqref{eq:inverse} to $\Pone z-\Ph z\in\Vh$ and use
\eqref{eq:prelim-local-projection} and~\eqref{eq:projection-estimate}. The argument in~\cite[equation~(3.22) and
Remark~3.4]{LZMW2019} gives~\eqref{eq:projection-residual}
upon taking the supremum over $v_h\in\Vh$ with $\norm{v_h}=1$.
These arguments apply to broken $H^2$ functions since they use
the two traces separately. For commutation with time
differentiation, see~\cite[Section~3.3, Step~5]{LZMWZ2020}.

\section{The linear equation with variable coefficients}
\label{sec:linear}
\label{sec:linear-tools}
\label{sec:linear-error}

\subsection{The numerical scheme and related estimates}
\label{sec:linear-notation}

We consider the periodic conservative equation
\begin{equation}
 u_t+(a(x)u)_x=0,
 \qquad \F_a(z)=-\partial_x(az).
 \label{eq:linear-pde}
\end{equation}
Let $a\in W^{1,\infty}_{\rm per}(\Omega)$ be independent of time
and fix $\mu>|\vartheta|$. At each interface $x_{j+1/2}$, set
$a_{j+1/2}=a(x_{j+1/2})$. We use the numerical flux
\begin{equation}
 \widehat\ell_a(w)_{j+\frac{1}{2}}
 =a_{j+\frac{1}{2}}\{w\}_{j+\frac{1}{2}}
 -\alpha_{j+\frac{1}{2}}[w]_{j+\frac{1}{2}},
 \qquad
 \alpha_{j+\frac{1}{2}}=\vartheta a_{j+\frac{1}{2}}+\mu|a_{j+\frac{1}{2}}|.
 \label{eq:linear-flux}
\end{equation}
Suppressing the interface subscript, we can equivalently write
\begin{equation}
 \widehat\ell_a(w)=
 \begin{cases}
 a\left(\frac{1}{2}+\vartheta+\mu\right)w^-+a\left(\frac{1}{2}-\vartheta-\mu\right)w^+,
 & a>0,\\[2pt]
 a\left(\frac{1}{2}+\vartheta-\mu\right)w^-+a\left(\frac{1}{2}-\vartheta+\mu\right)w^+,
 & a<0,\\[2pt]
 0, & a=0.
 \end{cases}
 \label{eq:projection-flux}
\end{equation}
For $\eta=z-\Ph z$ as in Proposition~\ref{prop:projection},
comparing~\eqref{eq:projection-flux} with
\eqref{eq:positive-weight}--\eqref{eq:negative-weight} shows that
$\widehat\ell_a(\eta)_{j+1/2}=0$ except possibly at the left endpoints
$x_{\beta_r-1/2}$ of expansion cells, where
$|a|\le h\norm{a'}_{L^\infty}$.

We use the numerical viscosity $\alpha$ in~\eqref{eq:linear-flux}
as the weight in~\eqref{eq:dissipation}. Since $\mu>|\vartheta|$
and $a$ is bounded,
\begin{equation}
 (\mu-|\vartheta|)|a|\le\alpha\le(\mu+|\vartheta|)|a|,
 \qquad \left|\alpha\pm\frac{a}{2}\right|^2\le C\alpha.
 \label{eq:alpha-bound}
\end{equation}

For the linear problem, we denote the DG operator in
\eqref{eq:intro-method} by $\Lh=\Lcoeff{a}:H^1(\Omh)\to\Vh$.
It is defined by
\begin{equation}
 (\Lh w,v_h)
 =\sum_j\int_{I_j}aw(v_h)_x\,\mathrm{d}x
  +\sum_j\widehat\ell_a(w)_{j+\frac{1}{2}}[v_h]_{j+\frac{1}{2}},
 \qquad v_h\in\Vh.
 \label{eq:linear-DG}
\end{equation}
For a smooth periodic solution $u$ of \eqref{eq:linear-pde},
consistency gives
\begin{equation}
 (\Lh u^n,v_h)=(u_t^n,v_h),\qquad \forall v_h\in\Vh.
 \label{eq:linear-consistency}
\end{equation}
In particular, $\Pzero\Lh u^n=\Pzero u_t^n$.

The second-order sdRKDG method based on the explicit midpoint rule
is given by
\begin{subequations} \label{eq:linear-scheme}
\begin{align}
 u_h^{n,1}&=u_h^n+\frac{\tau}{2}\Pzero\Lh u_h^n,\label{eq:linear-scheme1}
 \\
 u_h^{n+1}&=u_h^n+\tau\Lh u_h^{n,1}.\label{eq:linear-scheme2}
\end{align}
\end{subequations}
Since $\Pzero\Lh u_h^n$ is piecewise constant, the inner stage
updates only the cell averages and leaves the cellwise slopes
unchanged. Eliminating $u_h^{n,1}$ from~\eqref{eq:linear-scheme} gives
\begin{equation}
    u_h^{n+1} = \Rred u_h^n, \qquad \Rred=\Idop+\tau\Lh+\frac{\tau^2}{2}\Lh\Pzero\Lh.
    \label{eq:linear-propagator}
\end{equation}

\begin{lemma}[Cell-average estimate]
\label{lem:linear-average}
For any $z\in H^1(\Omh)$, we have
\begin{equation}
 \norm{\Pzero\Lh z}\le Ch^{-\frac{1}{2}}\norm{z}_{\Gamh}.
 \label{eq:linear-average-bound}
\end{equation}
The constant depends only on $\nu$, $\norm{a}_{L^\infty}$, and the
flux parameters.
\end{lemma}
\begin{proof}
Taking $w=z$ and $v_h=\mathbf{1}_{I_j}$ in \eqref{eq:linear-DG},
we obtain
\begin{equation}
 (\Pzero\Lh z)|_{I_j}
 =-\frac{\widehat\ell_a(z)_{j+\frac{1}{2}}
          -\widehat\ell_a(z)_{j-\frac{1}{2}}}{h_j}
 =(\Dh\widehat\ell_a(z))|_{I_j}.
 \label{eq:linear-average-identity}
\end{equation}
By \eqref{eq:linear-flux}, we have
$|\widehat\ell_a(z)_{j+1/2}|\le C(|z^-_{j+1/2}|+|z^+_{j+1/2}|)$.
The estimate \eqref{eq:linear-average-bound} now follows from
\eqref{eq:flux-difference} and \eqref{eq:norm-star}.
\end{proof}

\subsection{Main results}
\label{sec:linear-results}

The stability estimate requires only a $W^{1,\infty}$ bound on $a$.
The error estimate also uses the assumption on the zeros of $a$
in Section~\ref{sec:projection}. We prove the two estimates in
Sections~\ref{sec:linear-stability} and~\ref{sec:linear-proof},
respectively.

\begin{theorem}[Uniform variable-coefficient linear stability]
\label{thm:stability}
Suppose $a\in W^{1,\infty}_{\rm per}(\Omega)$ and $\mu>|\vartheta|$.
There are constants $C$ and $\lambda_0>0$, depending only on a bound for
$\norm{a}_{W^{1,\infty}}$, the flux parameters, and mesh regularity, such
that for every $w_h\in\Vh$,
\begin{equation}
 \norm{\Rred w_h}^2\le(1+C\tau)\norm{w_h}^2,
 \quad \frac{\tau}{h}\le\lambda_0.
 \label{eq:linear-stability}
\end{equation}
The constants require no positive lower bound on $|a|$.
\end{theorem}
\begin{theorem}[Variable-coefficient linear error estimate]
\label{thm:linear-error}
Let $a\in W^{1,\infty}_{\rm per}(\Omega)$ have finitely many isolated zeros,
or no zeros.  Assume the periodic solution of \eqref{eq:linear-pde} is
smooth on $[0,T]$ and satisfies $M_T<\infty$. Use the flux
\eqref{eq:linear-flux} with $\mu>|\vartheta|$, the quasi-uniform mesh
\eqref{eq:mesh}, and the initial value $u_h^0=\PG{a}u_0$.
There exist $h_0,\lambda_0,C>0$ such that, if $h\le h_0$ and
$\tau/h\le\lambda_0$, the solution of~\eqref{eq:linear-scheme} satisfies
\begin{equation}
 \max_{0\le n\tau\le T}\norm{u^n-u_h^n}\le C(h^2+\tau^2).
 \label{eq:linear-error-result}
\end{equation}
\end{theorem}

If $a\equiv0$, the DG operator vanishes and $u_h^n=u_h^0$.
In this case one may take $u_h^0=\Pone u_0$ and
apply~\eqref{eq:prelim-local-projection} directly.

\subsection{Proof of the stability estimate (Theorem~\ref*{thm:stability})}
\label{sec:linear-stability}

We extend the mode-reduction energy argument for constant advection in
\cite[Propositions 3.3--3.4 and Lemmas 3.5--3.7]{Sun2025}.
The variable coefficient creates bounded lower-order terms, which we
track explicitly.  In particular, the highest-mode estimates below
extend the bounds in~\cite[Lemma~3.5, equations~(3.7a) and~(3.7b)]{Sun2025}
to the sampled variable coefficient.

We replace $a(x)$ by its midpoint value $a_j=a(x_j)$ in each
volume integral and retain the exact interface values.
For $w,v\in\Vh$, integration by parts then gives a volume
term involving $a_jw_x$, which is constant on $I_j$. This term
vanishes for the test function $\Pperp v$. Keeping the interface
fluxes unchanged preserves the cell averages of the DG operator.
The resulting auxiliary operator $\Ls:\Vh\to\Vh$ is defined for $w,v\in\Vh$ by
\begin{equation}
 (\Ls w,v)=\sum_j\int_{I_j}a_jwv_x\,\mathrm{d}x
   +\sum_j\bigl(a_{j+\frac{1}{2}}\{w\}_{j+\frac{1}{2}}
          -\alpha_{j+\frac{1}{2}}[w]_{j+\frac{1}{2}}\bigr)[v]_{j+\frac{1}{2}}.
 \label{eq:sampled-L}
\end{equation}
By Lipschitz continuity, $|a_j-a_{j\pm1/2}|\le Ch$.

The last term in the RK2 energy identity~\eqref{eq:RK-energy-appendix}
is $\tau^4\norm{(\Ls)^2w}^2/4$ for the sampled operator.
Two inverse estimates give only $C(\tau/h)^4\norm{w}^2$.
To exploit the numerical dissipation, we retain the jumps of
both $w$ and $\Ls w$.

\begin{lemma}[Sampled-operator estimates]
\label{lem:sampled}
Under the assumptions of Theorem~\ref{thm:stability}, let
$w,v,q\in\Vh$ be arbitrary. Let $(\Ls)^*$ denote the $L^2$ adjoint
of $\Ls$. Then
\begin{align}
 ((\Ls+(\Ls)^*)w,v)&=-2\jumpip{w}{v}+B(w,v),
 \label{eq:symmetric}\\
 B(w,v)&=\sum_j\left[
 (a_j-a_{j+\frac{1}{2}})w^-_{j+\frac{1}{2}}v^-_{j+\frac{1}{2}}
 +(a_{j+\frac{1}{2}}-a_{j+1})w^+_{j+\frac{1}{2}}v^+_{j+\frac{1}{2}}
 \right],\label{eq:B-definition}\\
 |B(w,v)|&\le C\norm{w}\norm{v}.
 \label{eq:B-bound}
\end{align}
Moreover,
\begin{align}
 \norm{(\Ls w)_x}
 &\le C\bigl(h^{-\frac{3}{2}}\jumpnorm{w}+h^{-1}\norm{w}\bigr),
 \label{eq:slope-bound}\\
 \norm{\Ls q}
 &\le C\bigl(\norm{q_x}+h^{-\frac{1}{2}}\jumpnorm{q}+\norm{q}\bigr),
 \label{eq:L-bound}\\
 \norm{\Ls q}&\le Ch^{-1}\norm{q},
 \label{eq:L-inverse}\\
 \norm{\Pperp\Ls w}
 &\le C\bigl(h^{-\frac{1}{2}}\jumpnorm{w}+\norm{w}\bigr),
 \label{eq:high-forward}\\
 \norm{\Pperp(\Ls)^*w}&\le Ch^{-\frac{1}{2}}\jumpnorm{w}.
 \label{eq:high-adjoint}
\end{align}
\end{lemma}

\begin{proof}
We first derive two identities for arbitrary $w,v\in\Vh$.
After cellwise integration by parts in~\eqref{eq:sampled-L},
the boundary terms at $x_{j+1/2}$ satisfy
\begin{equation}
 a_j(wv)^-_{j+\frac{1}{2}}-a_{j+1}(wv)^+_{j+\frac{1}{2}}
 =(a_j-a_{j+\frac{1}{2}})(wv)^-_{j+\frac{1}{2}}
 +(a_{j+\frac{1}{2}}-a_{j+1})(wv)^+_{j+\frac{1}{2}}
 -a_{j+\frac{1}{2}}[wv]_{j+\frac{1}{2}}.
 \label{eq:sampled-boundary-identity}
\end{equation}
Here $(wv)^\pm_{j+1/2}=w^\pm_{j+1/2}v^\pm_{j+1/2}$. The first
two terms on the right sum to $B(w,v)$. Combining the last term
with the numerical flux and using
$[wv]_{j+1/2}=\{w\}_{j+1/2}[v]_{j+1/2}+\{v\}_{j+1/2}[w]_{j+1/2}$
gives the first identity below. The second follows from
$((\Ls)^*w,v)=(\Ls v,w)$ and~\eqref{eq:sampled-L}.
\begin{subequations} \label{eq:sampled-forms}
 \begin{align}
 (\Ls w,v)
 &=-\sum_j\int_{I_j}a_jw_xv\,\mathrm{d}x+B(w,v)
   -\sum_j[w]_{j+\frac{1}{2}}
 \bigl(a_{j+\frac{1}{2}}\{v\}_{j+\frac{1}{2}}
       +\alpha_{j+\frac{1}{2}}[v]_{j+\frac{1}{2}}\bigr),\label{eq:sampled-forms1}\\
 ((\Ls)^*w,v)
 &=\phantom{-}\sum_j\int_{I_j}a_jw_xv\,\mathrm{d}x
   +\sum_j[w]_{j+\frac{1}{2}}
 \bigl(a_{j+\frac{1}{2}}\{v\}_{j+\frac{1}{2}}
       -\alpha_{j+\frac{1}{2}}[v]_{j+\frac{1}{2}}\bigr).\label{eq:sampled-forms2}
 \end{align}
\end{subequations}
Adding the two identities gives~\eqref{eq:symmetric}.
Both coefficient differences in $B(w,v)$ are $O(h)$, so
$|B(w,v)|\le Ch\norm{w}_{\Gamh}\norm{v}_{\Gamh}$.
The trace inequality~\eqref{eq:inverse} gives~\eqref{eq:B-bound}.

For either sign, \eqref{eq:alpha-bound} gives
\begin{equation}
 \abs{a_{j+\frac{1}{2}}\{v\}_{j+\frac{1}{2}}
      \pm\alpha_{j+\frac{1}{2}}[v]_{j+\frac{1}{2}}}
 \le C\sqrt{\alpha_{j+\frac{1}{2}}}
 \left(\abs{v^-_{j+\frac{1}{2}}}+\abs{v^+_{j+\frac{1}{2}}}\right).
 \label{eq:sampled-flux-bound}
\end{equation}
By Cauchy--Schwarz, \eqref{eq:dissipation}, and~\eqref{eq:inverse},
\begin{equation}
 \abs{\sum_j[w]_{j+\frac{1}{2}}
   \bigl(a_{j+\frac{1}{2}}\{v\}_{j+\frac{1}{2}}
         \pm\alpha_{j+\frac{1}{2}}[v]_{j+\frac{1}{2}}\bigr)}
 \le C\jumpnorm{w}\norm{v}_{\Gamh}
 \le Ch^{-\frac{1}{2}}\jumpnorm{w}\norm{v}.
 \label{eq:sampled-interface-bound}
\end{equation}
For any $q\in\Vh$, substitute $q$ for $w$ in \eqref{eq:sampled-forms1}. The preceding estimate and~\eqref{eq:B-bound}
give
\begin{equation}
 \abs{(\Ls q,v)}
 \le C\bigl(\norm{q_x}+h^{-\frac{1}{2}}\jumpnorm{q}
                   +\norm{q}\bigr)\norm{v}.
 \label{eq:sampled-weak-bound}
\end{equation}
Taking the supremum over $\norm{v}=1$ proves~\eqref{eq:L-bound}.
Since $\alpha_{j+1/2}$ is uniformly bounded,
$\jumpnorm{q}\le C\norm{q}_{\Gamh}$. Thus~\eqref{eq:L-inverse}
follows from~\eqref{eq:L-bound} and~\eqref{eq:inverse}.

For~\eqref{eq:high-forward} and~\eqref{eq:high-adjoint}, test both
identities in~\eqref{eq:sampled-forms} with $\Pperp v$.
The volume terms vanish because $a_jw_x$ is constant on $I_j$ and
$\Pperp v$ has zero cell average. Since $\Pperp$ is an orthogonal
projection, the interface estimates give
\begin{align}
 \abs{(\Pperp\Ls w,v)}
 &=\abs{(\Ls w,\Pperp v)}
 \le C\bigl(h^{-\frac{1}{2}}\jumpnorm{w}+\norm{w}\bigr)\norm{v},
 \label{eq:high-forward-weak}\\
 \abs{(\Pperp(\Ls)^*w,v)}
 &=\abs{((\Ls)^*w,\Pperp v)}
 \le Ch^{-\frac{1}{2}}\jumpnorm{w}\norm{v}.
 \label{eq:high-adjoint-weak}
\end{align}
Taking the supremum over $\norm{v}=1$ proves both estimates.

Finally, $\Pzero\Ls w$ is cellwise constant. To prove the slope
estimate~\eqref{eq:slope-bound}, we use~\eqref{eq:inverse}
and~\eqref{eq:high-forward} to obtain
\begin{equation}
 \norm{(\Ls w)_x}=\norm{(\Pperp\Ls w)_x}
 \le Ch^{-1}\norm{\Pperp\Ls w}
 \le C\bigl(h^{-\frac{3}{2}}\jumpnorm{w}+h^{-1}\norm{w}\bigr).
 \label{eq:sampled-slope-estimate}
 \qedhere
\end{equation}
\end{proof}

\begin{proposition}[Stability of the sampled propagators]
\label{prop:sampled-stability}
Under the assumptions of Theorem~\ref{thm:stability}, define
\begin{equation}
 \Rsamp=\Idop+\tau\Ls+\frac{\tau^2}{2}(\Ls)^2,
 \qquad
 \Rredsamp
 =\Idop+\tau\Ls+\frac{\tau^2}{2}\Ls\Pzero\Ls.
 \label{eq:sampled-propagators}
\end{equation}
For $w\in\Vh$, set $q=\Ls w$ and
$J(w)=\tau\jumpnorm{w}^2+\tau^3\jumpnorm{q}^2$.
For sufficiently small $\tau/h$, we have
\begin{align}
 \norm{\Rsamp w}^2
 &\le(1+C\tau)\norm{w}^2-cJ(w),
 \label{eq:full-stability}\\
 \norm{\Rredsamp w}^2
 &\le(1+C\tau)\norm{w}^2-c'J(w),
 \label{eq:sampled-stability}
\end{align}
where $c,c'>0$ and $C$ are independent of $h$ and $\tau$.
\end{proposition}
\begin{proof}
Write $\lambda=\tau/h\le1$ and $J=J(w)$.

\emph{Full propagator.}
With $q=\Ls w$, the left-hand side of~\eqref{eq:L-bound} is
$\norm{(\Ls)^2w}$. On the right, we estimate
$\norm{q_x}=\norm{(\Ls w)_x}$ by~\eqref{eq:slope-bound}
and $\norm{q}=\norm{\Ls w}$ by~\eqref{eq:L-inverse} applied to $w$.
We retain $\jumpnorm{q}$ because its square occurs in $J$. Thus
\begin{equation}
 \begin{aligned}
 \norm{(\Ls)^2w}=\norm{\Ls q}
 &\le C\bigl(\norm{q_x}+h^{-\frac{1}{2}}\jumpnorm{q}
                      +\norm{q}\bigr)\\
 &\le C\bigl(h^{-\frac{3}{2}}\jumpnorm{w}
       +h^{-\frac{1}{2}}\jumpnorm{q}+h^{-1}\norm{w}\bigr).
 \end{aligned}
 \label{eq:L2-bound}
\end{equation}
Squaring~\eqref{eq:L2-bound} and multiplying by $\tau^4$ yields
\begin{equation}
 \tau^4\norm{\Ls q}^2
 \le C\bigl(\lambda^3\tau\jumpnorm{w}^2
       +\lambda\tau^3\jumpnorm{q}^2+\lambda^2\tau^2\norm{w}^2\bigr).
 \label{eq:fourth-term}
\end{equation}
Using~\eqref{eq:symmetric} in~\eqref{eq:RK-energy-appendix} gives
\begin{equation}
 \begin{aligned}
 \norm{\Rsamp w}^2
 &=\norm{w}^2-\tau\bigl(2\jumpnorm{w}^2+2\tau\jumpip{w}{q}
                         +\tau^2\jumpnorm{q}^2\bigr)\\
 &\quad+\tau B(w,w)+\tau^2 B(w,q)+\frac{\tau^3}{2}B(q,q)
             +\frac{\tau^4}{4}\norm{\Ls q}^2.
 \end{aligned}
 \label{eq:sampled-energy-identity}
\end{equation}
The quadratic form in the jumps of $w$ and $\tau q$ has matrix
$\left(\begin{smallmatrix}2&1\\1&1\end{smallmatrix}\right)$
with smallest eigenvalue $c_0=(3-\sqrt{5})/2$. Thus the jump terms
contribute at most $-c_0J$.
By~\eqref{eq:B-bound} and~\eqref{eq:L-inverse}, the three terms
involving $B$ are bounded in absolute value by
$C\tau(1+\lambda+\lambda^2)\norm{w}^2$.
By~\eqref{eq:fourth-term}, the last term is at most
$C\lambda J+C\tau^2\norm{w}^2$. Taking $\lambda$ small enough
that $C\lambda\le c_0/2$ proves~\eqref{eq:full-stability}.

\emph{Reduced propagator.}
Set $\Kh=\Ls\Pperp\Ls$. Since $\Pperp=\Idop-\Pzero$,
\begin{equation}
 \Rredsamp w
 =\Rsamp w-\frac{\tau^2}{2}\Kh w,
 \qquad \Kh w=\Ls\Pperp q.
 \label{eq:sampled-reduction}
\end{equation}
Applying~\eqref{eq:L-inverse} to $\Pperp q$ gives
$\norm{\Kh w}\le Ch^{-1}\norm{\Pperp q}$. Since $q=\Ls w$,
\eqref{eq:high-forward} yields
\begin{equation}
 \tau^4\norm{\Kh w}^2
 \le C\tau^4 h^{-2}\norm{\Pperp q}^2
 \le C\bigl(\lambda^3J+\tau^2\lambda^2\norm{w}^2\bigr).
 \label{eq:K-square}
\end{equation}
To estimate the cross term, write
$\Rsamp w=w+\tau q+\tau^2\Ls q/2$.
Since $\jumpnorm{\Ls q}\le Ch^{-1/2}\norm{\Ls q}$ by
\eqref{eq:dissipation} and~\eqref{eq:inverse}, we have
\begin{align}
 \tau\jumpnorm{\Rsamp w}^2
 &\le C\bigl(J+\tau^5\jumpnorm{\Ls q}^2\bigr)
 \le C\bigl(J+\lambda\tau^4\norm{\Ls q}^2\bigr)
 \le C\bigl(J+\tau^2\norm{w}^2\bigr),
 \label{eq:R-jump}
\end{align}
where the last step uses~\eqref{eq:fourth-term}.
By orthogonality of $\Pperp$ and
\eqref{eq:high-forward}--\eqref{eq:high-adjoint},
\begin{equation}
 |(\Rsamp w,\Kh w)|
 =|(\Pperp(\Ls)^*\Rsamp w,\Pperp q)|
 \le Ch^{-\frac{1}{2}}\jumpnorm{\Rsamp w}
       \bigl(h^{-\frac{1}{2}}\jumpnorm{w}+\norm{w}\bigr).
 \label{eq:sampled-cross-product}
\end{equation}
Multiplying by $\tau^2$ and using~\eqref{eq:R-jump} and
$\tau\jumpnorm{w}^2\le J$, we obtain
\begin{equation}
 \begin{aligned}
 \tau^2|(\Rsamp w,\Kh w)|
 &\le C\bigl(J+\tau^2\norm{w}^2\bigr)^{\frac{1}{2}}
       \bigl(\lambda J^{\frac{1}{2}}+\tau\sqrt{\lambda}\norm{w}\bigr)\\
 &\le(C\lambda+\varepsilon)J+C_\varepsilon\tau^2\norm{w}^2.
 \end{aligned}
 \label{eq:K-cross}
\end{equation}
Expanding the square gives
\begin{equation}
 \norm{\Rredsamp w}^2
 =\norm{\Rsamp w}^2
 -\tau^2(\Rsamp w,\Kh w)+\frac{\tau^4}{4}\norm{\Kh w}^2.
 \label{eq:sampled-square-expansion}
\end{equation}
By~\eqref{eq:full-stability}, \eqref{eq:K-square}, and~\eqref{eq:K-cross},
the coefficient of $J$ in the resulting bound is at most
$-c+C\lambda^3+C\lambda+\varepsilon$. Choosing $\varepsilon$ and then
$\lambda$ sufficiently small proves~\eqref{eq:sampled-stability}.
\end{proof}

\begin{proof}[Proof of Theorem~\ref{thm:stability}]
Set $\Eh=\Lh-\Ls$ on $\Vh$. The interface terms in~\eqref{eq:linear-DG}
and~\eqref{eq:sampled-L} coincide, so
\begin{equation}
 (\Eh w,v)=\sum_j\int_{I_j}(a-a_j)wv_x\,\mathrm{d}x,\qquad w,v\in\Vh.
 \label{eq:coefficient-perturbation}
\end{equation}
Since $\norm{a-a_j}_{L^\infty(I_j)}\le Ch$, the inverse
estimate~\eqref{eq:inverse} gives $\norm{\Eh w}\le C\norm{w}$.
Testing with $v\in\Vzero$ gives $\Pzero\Eh=0$.
Thus $\Pzero\Lh=\Pzero\Ls$. Substituting this identity and
$\Lh=\Ls+\Eh$ into~\eqref{eq:linear-propagator} and
using~\eqref{eq:L-inverse} yields
\begin{equation}
 \Rred-\Rredsamp
 =\tau\Eh\left(\Idop+\frac{\tau}{2}\Pzero\Ls\right),
 \qquad \norm{\Rred-\Rredsamp}_{\Vh\to\Vh}\le C\tau.
 \label{eq:coefficient-transfer}
\end{equation}
By~\eqref{eq:sampled-stability} and~\eqref{eq:coefficient-transfer},
$\norm{\Rred w}\le\bigl((1+C\tau)^{1/2}+C\tau\bigr)\norm{w}$.
Squaring and using $\tau\le1$ proves~\eqref{eq:linear-stability}.
\end{proof}

\subsection{Proof of the linear error estimate (Theorem~\ref*{thm:linear-error})}
\label{sec:linear-proof}

The choice $W^n=\Ph u^n$ generally fails to reproduce the
projected inner stage. We first identify the resulting mismatch
in the error equation. We then construct $W^n$ to eliminate it
and combine the remaining defect estimate with
Theorem~\ref{thm:stability}.

\subsubsection{Error identity}
\label{sec:linear-generic}

Let $U^{n,1}$ denote the inner stage of the explicit midpoint
rule starting from the exact solution $u^n$, and let $S^n$ be
its spatial projection. Thus
\begin{equation}
 U^{n,1}=u^n+\frac{\tau}{2}u_t^n,\qquad S^n=\Ph U^{n,1}.
 \label{eq:linear-predictor}
\end{equation}
Leave $W^n\in\Vh$ arbitrary for now, and set
\begin{equation}
 \begin{gathered}
 \xi^n=W^n-u_h^n,\qquad \xi^{n,1}=S^n-u_h^{n,1},\\
 e_W^n=W^n-u^n,\qquad u^n-u_h^n=\xi^n-e_W^n.
 \end{gathered}
 \label{eq:linear-error-split}
\end{equation}
Introduce the inner-stage mismatch and outer-step defect:
\begin{align}
 \kappa_W^n&=S^n-W^n-\frac{\tau}{2}\Pzero\Lh W^n,
 \label{eq:linear-stage-defect}\\
 d_W^n&=W^{n+1}-W^n-\tau\Lh S^n.
 \label{eq:linear-step-defect}
\end{align}
\begin{proposition}[Linear error identity for a generic reference]
\label{prop:linear-generic}
For an arbitrary reference sequence $W^n\in\Vh$, the errors and defects
defined above satisfy
\begin{subequations}\label{eq:linear-generic}
    \begin{align}
 \xi^{n,1}&=\left(\Idop+\frac{\tau}{2}\Pzero\Lh\right)\xi^n+\kappa_W^n,
 \label{eq:linear-generic-inner}\\
 \xi^{n+1}&=\Rred\xi^n+\tau\Lh\kappa_W^n+d_W^n.
 \label{eq:linear-generic-recurrence}
\end{align}
\end{subequations}
\end{proposition}
\begin{proof}
By~\eqref{eq:linear-stage-defect}, we have
$S^n=W^n+(\tau/2)\Pzero\Lh W^n+\kappa_W^n$.
Subtracting~\eqref{eq:linear-scheme1} from this identity gives
\eqref{eq:linear-generic-inner}. Similarly, subtracting
\eqref{eq:linear-scheme2} from
$W^{n+1}=W^n+\tau\Lh S^n+d_W^n$, which follows from
\eqref{eq:linear-step-defect}, yields
$\xi^{n+1}=\xi^n+\tau\Lh\xi^{n,1}+d_W^n$.
Substituting~\eqref{eq:linear-generic-inner} into this last
identity gives~\eqref{eq:linear-generic-recurrence}.
\end{proof}
Thus the generic reference produces the additional term
$\tau\Lh\kappa_W^n$.  With the direct choice $W^n=\Ph u^n$,
substitution of~\eqref{eq:linear-predictor} into~\eqref{eq:linear-stage-defect}
and consistency~\eqref{eq:linear-consistency} give
\begin{equation}
 \kappa_{\Ph u}^n
 =\frac{\tau}{2}(\Ph-\Pzero)u_t^n
   +\frac{\tau}{2}\Pzero\Lh(u^n-\Ph u^n).
 \label{eq:linear-ordinary-mismatch}
\end{equation}
By~\eqref{eq:P0-estimate} and~\eqref{eq:projection-estimate},
the first term is $O(\tau h)$ in $L^2$, while
\eqref{eq:projection-residual} bounds the second by $C\tau h^2$.
Thus a direct inverse estimate gives only
$\norm{\tau\Lh\kappa_{\Ph u}^n}\le C\tau^2$.
When $\tau$ is proportional to $h$, this bound is one order
larger than the required $O(\tau h^2+\tau^3)$.

\subsubsection{Elimination of the stage mismatch\texorpdfstring{ $\kappa_W^n$}{}}
\label{sec:linear-W}

We choose $W^n$ so that $\kappa_W^n=0$ exactly.  By
\eqref{eq:linear-stage-defect}, the required equation is
\begin{equation}
 \left(\Idop+\frac{\tau}{2}\Pzero\Lh\right)W^n
 =\Ph\left(u^n+\frac{\tau}{2}u_t^n\right).
 \label{eq:linear-matching}
\end{equation}
Equivalently, $W^n=\Pstar{a} u^n$, where
\begin{equation}
 \Pstar{a} z=\left(\Idop+\frac{\tau}{2}\Pzero\Lh\right)^{-1}
           \Ph\left(z+\frac{\tau}{2}\F_a(z)\right).
 \label{eq:linear-W-operator}
\end{equation}
For constant advection with the upwind flux and its Gauss--Radau
projection, this recovers the approximation operator of
Sun~\cite[Lemma~4.7, equation~(4.15)]{Sun2025}.
We suppress the dependence of $\Pstar{a}$ on $\tau$.
This approximation operator need not be a projection.

Since the inner stage changes only cell averages,
\eqref{eq:linear-matching} requires $W^n$ to have the same cellwise
slopes as $S^n$. Let $V^n$ be the piecewise linear function with
these slopes and the cell averages of $u^n$. Then $W^n-V^n$ is
piecewise constant. We give the construction for independent data
$z$ and $g$ so that it also applies to time increments in the
nonlinear analysis.
\begin{lemma}[Approximation with the slopes of the projected stage]
\label{lem:stage-center}
Let $\Ph$ be as in Proposition~\ref{prop:projection}.
For $z,g\in H^2(\Omega)$, set
\begin{equation}
 S=\Ph\left(z+\frac{\tau}{2}g\right),\qquad
 V=\Pzero z+\Pperp S,\qquad \zeta=V-z.
 \label{eq:center-general}
\end{equation}
Then
\begin{equation}
 V=\Ph z+\frac{\tau}{2}(\Ph-\Pzero)g
  =S-\frac{\tau}{2}\Pzero g.
 \label{eq:center-identity}
\end{equation}
Moreover, $\zeta$ depends linearly on $(z,g)$ and satisfies
\begin{equation}
 \norm{\zeta}_{*,h}+h^{\frac{1}{2}}\norm{\zeta}_{L^\infty}
 \le C\left(h^2\norm{z+\frac{\tau}{2}g}_{H^2}
             +\tau h\abs{g}_{H^1}\right).
 \label{eq:zeta-general}
\end{equation}
\end{lemma}
\begin{proof}
Mean preservation~\eqref{eq:mean-preservation} gives
$\Pzero S=\Pzero z+(\tau/2)\Pzero g$.
Substituting this into $V=\Pzero z+S-\Pzero S$ and using the
linearity of $\Ph$ gives~\eqref{eq:center-identity}. Hence
\begin{equation}
 \zeta=(\Ph-\Idop)\left(z+\frac{\tau}{2}g\right)
       +\frac{\tau}{2}(\Idop-\Pzero)g.
 \label{eq:zeta-decomposition}
\end{equation}
This expression is linear in $(z,g)$. Applying
\eqref{eq:projection-estimate}--\eqref{eq:projection-infty} to the
first term and~\eqref{eq:P0-estimate} to the second
gives~\eqref{eq:zeta-general}.
\end{proof}

Taking $(z,g)=(u^n,u_t^n)$ in Lemma~\ref{lem:stage-center}
and using~\eqref{eq:regularity} and $\tau\le\lambda_0h$, we obtain
$\norm{V^n-u^n}_{*,h}\le Ch^2$. We next show that the
stage-matching condition~\eqref{eq:linear-matching} uniquely
determines $W^n$ and that $\norm{W^n-u^n}_{*,h}\le Ch^2$.

\begin{proposition}[Linear stage-matching approximation]
\label{prop:linear-W}
Under the coefficient and projection assumptions of
Theorem~\ref{thm:linear-error}, let $z\in H^2_{\rm per}(\Omega)$ and
$g=\F_a(z)\in H^2_{\rm per}(\Omega)$.  For sufficiently small
$\tau/h$, the operator in~\eqref{eq:linear-W-operator} is well
defined, linear, and satisfies
\begin{align}
 \norm{\Pstar{a} z-z}_{*,h}
 &\le Ch^2\bigl(\norm{z}_{H^2}+\norm{g}_{H^2}\bigr),
 \label{eq:linear-W-approx}\\
 \norm{\Pstar{a} z-z}_{L^\infty}
 &\le Ch^{\frac{3}{2}}\bigl(\norm{z}_{H^2}+\norm{g}_{H^2}\bigr).
 \label{eq:linear-W-infty}
\end{align}
For $W^n=\Pstar{a} u^n$, in particular, $\kappa_W^n=0$ and
\begin{equation}
 \norm{W^n-u^n}_{*,h}\le Ch^2M_T.
 \label{eq:linear-W-solution}
\end{equation}
\end{proposition}
\begin{proof}
By~\eqref{eq:inverse} and~\eqref{eq:linear-average-bound},
$\norm{(\tau/2)\Pzero\Lh}_{\Vh\to\Vh}\le C\tau/h$.
For sufficiently small $\tau/h$, the Neumann series implies
that $\Idop+(\tau/2)\Pzero\Lh$ is invertible with a uniformly
bounded inverse. Hence $\Pstar{a}$ is well defined and linear.

With $g=\F_a(z)$, let $S,V,\zeta$ be as in~\eqref{eq:center-general}.
Set $W=\Pstar{a}z$ and $\delta=W-V$. Since $W-z=\zeta+\delta$ and
Lemma~\ref{lem:stage-center} bounds $\zeta$, it suffices to estimate
$\delta$. By consistency of
\eqref{eq:linear-DG}, we have $\Pzero\Lh z=\Pzero g$.
It follows from~\eqref{eq:center-identity} that
$V+(\tau/2)\Pzero\Lh z=S$.
Subtracting this identity from
$W+(\tau/2)\Pzero\Lh W=S$ and using $W-z=\delta+\zeta$,
we obtain
\begin{equation}
 \delta+\frac{\tau}{2}\Pzero\Lh\delta
 =-\frac{\tau}{2}\Pzero\Lh\zeta.
 \label{eq:linear-delta}
\end{equation}
Using the uniform inverse bound established above,
\eqref{eq:linear-average-bound}, and~\eqref{eq:norm-star},
we deduce from~\eqref{eq:linear-delta} that
\begin{equation}
 \begin{aligned}
 \norm{\delta}
 &=\frac{\tau}{2}
 \norm{\left(\Idop+\frac{\tau}{2}\Pzero\Lh\right)^{-1}
 \Pzero\Lh\zeta}\le C\tau\norm{\Pzero\Lh\zeta}
 \le C\tau h^{-\frac{1}{2}}\norm{\zeta}_{\Gamh}
 \le C\frac{\tau}{h}\norm{\zeta}_{*,h}.
 \end{aligned}
 \label{eq:delta-linear-estimate}
\end{equation}
Since $\delta\in\Vh$, the inverse inequalities
\eqref{eq:inverse} give
$\norm{\delta}_{*,h}\le C\norm{\delta}$ and
$\norm{\delta}_{L^\infty}\le Ch^{-1/2}\norm{\delta}$.
Combining these bounds with~\eqref{eq:delta-linear-estimate}
and~\eqref{eq:zeta-general} and using $\tau\le\lambda_0h$
gives~\eqref{eq:linear-W-approx}--\eqref{eq:linear-W-infty}.

Finally, for $z=u^n$, we have $g=u_t^n$, so
\eqref{eq:linear-W-approx} gives~\eqref{eq:linear-W-solution}.
The defining equation~\eqref{eq:linear-matching} gives
$\kappa_W^n=0$.
\end{proof}

\subsubsection{Estimate of the outer-step defect\texorpdfstring{ $d_W^n$}{}}
\label{sec:linear-defect}

For the reference constructed above, the remaining defect is $d_W^n$.
Its estimate combines the temporal increment of the reference error,
the explicit-midpoint truncation error, and the effect of replacing $U^{n,1}$ by $S^n$ in the final update.

\begin{lemma}[Temporal increment of the linear reference error]
\label{lem:linear-W-time}
Under the assumptions of Theorem~\ref{thm:linear-error}, let
$W^n=\Pstar{a}u^n$ and $e_W^n=W^n-u^n$.
For sufficiently small $\tau/h$ and $t_{n+1}\le T$, we have
\begin{equation}
 \norm{e_W^{n+1}-e_W^n}_{*,h}
 \le C\tau h^2M_T.
 \label{eq:linear-W-time}
\end{equation}
\end{lemma}
\begin{proof}
Since $\Pstar{a}-\Idop$ is fixed and linear,
\begin{equation}
 e_W^{n+1}-e_W^n
 = (\Pstar{a}-\Idop)(u^{n+1}-u^n).
 \label{eq:linear-reference-increment}
\end{equation}
The $H^2$ norm of $u^{n+1}-u^n$ is at most $\tau M_T$, and
\begin{equation}
 \F_a(u^{n+1}-u^n)=u_t^{n+1}-u_t^n,
 \qquad \norm{u_t^{n+1}-u_t^n}_{H^2}\le\tau M_T.
 \label{eq:linear-operator-increment}
\end{equation}
Applying \eqref{eq:linear-W-approx} to this time increment proves the
claim.
\end{proof}

\begin{lemma}[Local truncation error of the explicit midpoint rule]
\label{lem:linear-midpoint}
Under the assumptions of Theorem~\ref{thm:linear-error}, $U^{n,1}$ in
\eqref{eq:linear-predictor} satisfies
\begin{equation}
 r_{\mathrm{mid},a}^n:=u^{n+1}-u^n-\tau\F_a(U^{n,1}),
 \qquad \norm{r_{\mathrm{mid},a}^n}\le C\tau^3,
 \label{eq:linear-midpoint-bound}
\end{equation}
for $t_{n+1}\le T$.
\end{lemma}
\begin{proof}
Linearity and the PDE give
$\F_a(U^{n,1})=u_t^n+\tau u_{tt}^n/2$.
The bound follows from the $L^2$ Taylor expansion
$u^{n+1}-u^n=\tau u_t^n+\tau^2u_{tt}^n/2+O_{L^2}(\tau^3)$.
\end{proof}

\begin{proposition}[Linear projected-stage and reference defects]
\label{prop:linear-defect}
Under the assumptions of Theorem~\ref{thm:linear-error}, let
$S^n=\Ph U^{n,1}$ and $W^n=\Pstar{a} u^n$. For sufficiently small $h$ and $\tau/h$, we have
\begin{align}
 \norm{\Lh(U^{n,1}-S^n)}&\le Ch^2,
 \label{eq:linear-projected-stage}\\
 \norm{d_W^n}&\le C\tau(h^2+\tau^2),\qquad t_{n+1}\le T.
 \label{eq:linear-defect-bound}
\end{align}
\end{proposition}
\begin{proof}
Applying \eqref{eq:projection-residual} to $U^{n,1}$ gives
\eqref{eq:linear-projected-stage}.
Since $U^{n,1}$ is continuous and periodic, consistency
gives $\Lh U^{n,1}=\Pone\F_a(U^{n,1})$.
In~\eqref{eq:linear-step-defect}, substitute $W^m=u^m+e_W^m$
for $m=n,n+1$ and add and subtract $\tau\Lh U^{n,1}$.
By the orthogonality of $\Pone$ and~\eqref{eq:linear-midpoint-bound},
we obtain for every $v_h\in\Vh$
\begin{equation}
 \begin{aligned}
 (d_W^n,v_h)
 &=(e_W^{n+1}-e_W^n,v_h)+(r_{\mathrm{mid},a}^n,v_h)\\
 &\quad+\tau\bigl(\Lh(U^{n,1}-S^n),v_h\bigr).
 \end{aligned}
 \label{eq:linear-defect-decomposition}
\end{equation}
The temporal approximation estimate \eqref{eq:linear-W-time} bounds the
first term by $C\tau h^2\norm{v_h}$.  Lemma~\ref{lem:linear-midpoint} controls the second.  Estimate~\eqref{eq:linear-projected-stage} bounds the third by $C\tau h^2\norm{v_h}$.
Taking the supremum over $\norm{v_h}=1$ proves
\eqref{eq:linear-defect-bound}.
\end{proof}

\subsubsection{Global error bound}
\label{sec:linear-completion}

\begin{proof}[Proof of Theorem~\ref{thm:linear-error}]
Choose $W^n=\Pstar{a} u^n$.  Equation \eqref{eq:linear-matching} sets
$\kappa_W^n=0$, so \eqref{eq:linear-generic-recurrence} becomes
\begin{equation}
 \xi^{n+1}=\Rred\xi^n+d_W^n.
 \label{eq:linear-recurrence}
\end{equation}
Theorem~\ref{thm:stability}, Proposition~\ref{prop:linear-defect}, and Young's
inequality give
\begin{equation}
 \begin{aligned}
 \norm{\xi^{n+1}}^2
 &\le(1+\tau)\norm{\Rred\xi^n}^2
         +(1+\tau^{-1})\norm{d_W^n}^2\\
 &\le(1+C\tau)\norm{\xi^n}^2+C\tau(h^4+\tau^4).
 \end{aligned}
 \label{eq:linear-energy}
\end{equation}
Since $u_h^0=\Ph u_0$, \eqref{eq:projection-estimate} and
Proposition~\ref{prop:linear-W} give
$\norm{\xi^0}\le\norm{W^0-u_0}+\norm{u_0-\Ph u_0}\le Ch^2$.
Lemma~\ref{lem:gronwall} implies
$\norm{\xi^n}\le C(h^2+\tau^2)$.
Finally use \eqref{eq:linear-error-split} and
\eqref{eq:linear-W-solution}.
\end{proof}

\section{Nonlinear scalar conservation laws}
\label{sec:nonlinear}

\subsection{Problem-specific notation and the numerical scheme}
\label{sec:nonlinear-notation}

We now consider the periodic scalar conservation law
\begin{equation}
 u_t+f(u)_x=0,
 \qquad \F_f(z)=-\partial_xf(z).
 \label{eq:nonlinear-pde}
\end{equation}
For fixed $\mu>|\vartheta|$, we use the GLLF flux
of~\cite[equations~(2.2a)--(2.2b)]{LZMWZ2020} given by
\begin{align}
 \widehat f(p,q)
 &=\left(\frac{1}{2}+\vartheta\right)f(p)
   +\left(\frac{1}{2}-\vartheta\right)f(q)
   -\mu m(p,q)(q-p), \label{eq:gllf}\\
 m(p,q)&=\max_{\omega\in[\min(p,q),\max(p,q)]}|f'(\omega)|.
 \label{eq:wavespeed}
\end{align}
For $w\in H^1(\Omh)$ taking values in a compact interval
on which $f$ is continuously differentiable,
define $\Fh(w)\in\Vh$ by
\begin{equation}
 (\Fh(w),v_h)
 =\sum_j\int_{I_j}f(w)(v_h)_x\,\mathrm{d}x
   +\sum_j\widehat f\bigl(w^-_{j+\frac{1}{2}},w^+_{j+\frac{1}{2}}\bigr)
            [v_h]_{j+\frac{1}{2}},
 \qquad v_h\in\Vh.
 \label{eq:nonlinear-DG}
\end{equation}
For a smooth periodic solution $u$ of \eqref{eq:nonlinear-pde},
consistency gives
\begin{equation}
 (\Fh(u^n),v_h)=(u_t^n,v_h),\qquad \forall v_h\in\Vh.
 \label{eq:consistency}
\end{equation}
In particular, $\Pzero\Fh(u^n)=\Pzero u_t^n$.

The nonlinear reduced-stage scheme is
\begin{subequations}\label{eq:scheme-intro}
\begin{align}
 u_h^{n,1}&=u_h^n+\frac{\tau}{2}\Pzero\Fh(u_h^n),
  \label{eq:scheme-intro1}\\
  u_h^{n+1}&=u_h^n+\tau\Fh(u_h^{n,1}). \label{eq:scheme-intro2}
 \end{align}
\end{subequations}
We denote the inner-stage DG operator by $\Fzero=\Pzero\Fh$.

For each time level define the frozen coefficient and interface values by
\begin{equation}
 a^n(x)=f'(u^n(x)),\qquad
 a^n_{j+\frac{1}{2}}=a^n(x_{j+\frac{1}{2}}),\qquad
 \alpha^n_{j+\frac{1}{2}}=\vartheta a^n_{j+\frac{1}{2}}+\mu|a^n_{j+\frac{1}{2}}|.
 \label{eq:frozen-coefficient}
\end{equation}
Let $\Lhn=\Lcoeff{a^n}$ denote the linear DG operator
\eqref{eq:linear-DG} with coefficient $a^n$. For $w\in H^1(\Omh)$ and $v_h\in\Vh$, we have
\begin{equation}
 (\Lhn w,v_h)=\sum_j\int_{I_j}a^n w(v_h)_x\,\mathrm{d}x
 +\sum_j\bigl(a^n_{j+\frac{1}{2}}\{w\}_{j+\frac{1}{2}}
      -\alpha^n_{j+\frac{1}{2}}[w]_{j+\frac{1}{2}}\bigr)[v_h]_{j+\frac{1}{2}}.
 \label{eq:nonlinear-frozen-DG}
\end{equation}
At a sonic interface, $a^n_{j+1/2}=0$ and hence
$\alpha^n_{j+1/2}=0$. The coefficient $\mu m(p,q)$
in~\eqref{eq:gllf} can still be positive for distinct numerical traces.

By Proposition~\ref{prop:projection}, the same projection can be used
at every time level if the sign partition of $a^n$ remains fixed.
The following lemma establishes this property.

\begin{lemma}[Stationary sonic set]
\label{lem:sonic}
Let $u$ be a smooth solution of~\eqref{eq:nonlinear-pde} and assume
$f\in C^2$ on a neighborhood of its range. Then the set
$\{x:f'(u(x,t))=0\}$ and the sign of $f'(u)$ on each component
of its complement are independent of $t$.
\end{lemma}

\begin{proof}
Along a characteristic, $u(X(t;\xi),t)=u_0(\xi)$ and
$X(t;\xi)=\xi+t f'(u_0(\xi))$, with positions understood periodically.
The characteristic flow is a diffeomorphism while the solution is smooth.
A zero of $f'(u_0)$ therefore generates a stationary characteristic;
conversely, every zero at time $t$ lies on such a characteristic.
The zero sets coincide, and continuity fixes the signs on the components
of their complement.
\end{proof}
Assume that $a^0=f'(u_0)$ has finitely many isolated zeros or no
zeros. By Lemma~\ref{lem:sonic} and Proposition~\ref{prop:projection},
\begin{equation}
 \Ph:=\PG{a^0}=\PG{a^n},\qquad 0\le t_n\le T.
 \label{eq:fixed-projection}
\end{equation}
Thus the coefficient $a^n$ can vary in time while the projection
remains fixed. The time independence of the piecewise-global projection
was also exploited by Li et al.~\cite[Sections~3.1.1
and~3.3]{LZMWZ2020} to estimate the time derivative of
the projection error in their semidiscrete GLLF analysis.
For fourth-order fully discrete RKDG error estimates with and without
sonic points, see~\cite[Theorem~2.1]{AXSZ2022}.

\subsection{Main result}
\label{sec:nonlinear-result}

\begin{theorem}[Nonlinear error estimate]
\label{thm:nonlinear-error}
Let the periodic solution of \eqref{eq:nonlinear-pde} be smooth on $[0,T]$
with $M_T<\infty$ as in~\eqref{eq:regularity}.
Assume that $f$ is $C^2$ on a neighborhood of the range of $u$
and that $f'(u_0)$ has finitely many
isolated zeros, or no zeros.  Use the GLLF flux
\eqref{eq:gllf}--\eqref{eq:wavespeed} with $\mu>|\vartheta|$, the
quasi-uniform mesh \eqref{eq:mesh}, and $u_h^0=\Ph u_0$, where $\Ph$ is
the fixed projection determined by the initial sign partition.
There exist $h_0,\lambda_0,C>0$, independent of $h,\tau,n$, such that
\begin{equation}
 \max_{0\le n\tau\le T}\norm{u^n-u_h^n}\le C(h^2+\tau^2),
 \qquad h\le h_0,\quad \frac{\tau}{h}\le\lambda_0.
 \label{eq:nonlinear-result}
\end{equation}
\end{theorem}

\subsection{Proof of the nonlinear error estimate (Theorem~\ref*{thm:nonlinear-error})}
\label{sec:nonlinear-proof}

We follow the strategy of Section~\ref{sec:linear-proof}.
A contraction argument establishes that the nonlinear
stage-matching approximation is well defined. We then estimate
the time increment of the reference error by comparing numerical
fluxes at consecutive time levels.
Linearizing both stages
about $u^n$ introduces two remainders, which we bound under an
induction hypothesis. In Section~\ref{sec:bootstrap}, we use the
resulting one-step estimate to close the induction.

Fix a compact interval $K$ in the neighborhood specified in
Theorem~\ref{thm:nonlinear-error} so that the range of $u$ lies
in the interior of $K$. Since this range is compact, for each
fixed $C>0$ and all sufficiently small $h$, every state within
$Ch$ of an exact solution value belongs to $K$. We use this fact
implicitly below.

\subsubsection{Error identity}
\label{sec:generic-error}

As in~\eqref{eq:linear-predictor}, the inner stage starting
from $u^n$ and its spatial projection are
\begin{equation}
 U^{n,1}=u^n+\frac{\tau}{2}u_t^n,\qquad S^n=\Ph U^{n,1}.
 \label{eq:nonlinear-predictor}
\end{equation}
For an arbitrary $W^n\in\Vh$, set
\begin{equation}
 \begin{gathered}
 \xi^n=W^n-u_h^n,\qquad \xi^{n,1}=S^n-u_h^{n,1},\\
 e_W^n=W^n-u^n,\qquad u^n-u_h^n=\xi^n-e_W^n.
 \end{gathered}
 \label{eq:generic-error}
\end{equation}
Define its two defects by
\begin{align}
 \kappa_W^n&=S^n-W^n-\frac{\tau}{2}\Pzero\Fh(W^n),
 \label{eq:stage-defect}\\
 d_W^n&=W^{n+1}-W^n-\tau\Fh(S^n).
 \label{eq:step-defect}
\end{align}
Define the nonlinear remainder operator by
\begin{equation}
 \Qhn(z,y)=\Fh(z)-\Fh(y)-\Lhn(z-y).
 \label{eq:Q-definition}
\end{equation}
Put $q_0^n=\Qhn(W^n,u_h^n)$ and
$q_1^n=\Qhn(S^n,u_h^{n,1})$.  These are exact definitions; no
smallness assumption is needed to derive the following identity.

\begin{proposition}[Nonlinear error identity for a generic reference]
\label{prop:generic}
Let $W^n$ be an arbitrary reference sequence. Whenever $\Fh$ is
defined at $W^n$, $S^n$, $u_h^n$, and $u_h^{n,1}$, we have
\begin{align}
 \xi^{n,1}
 &=\left(\Idop+\frac{\tau}{2}\Pzero \Lhn\right)\xi^n
    +\frac{\tau}{2}\Pzero q_0^n+\kappa_W^n,
 \label{eq:generic-inner}\\
 \xi^{n+1}
 &=\Rhn\xi^n
    +\tau \Lhn\kappa_W^n
    +\frac{\tau^2}{2}\Lhn\Pzero q_0^n
    +\tau q_1^n+d_W^n,
 \label{eq:generic-recurrence}\\
 \Rhn&=\Idop+\tau \Lhn+\frac{\tau^2}{2}\Lhn\Pzero \Lhn.
 \label{eq:reduced-propagator}
\end{align}
The inner-stage identity~\eqref{eq:generic-inner} requires
$\Fh$ only at $W^n$ and $u_h^n$.
\end{proposition}
\begin{proof}
By~\eqref{eq:stage-defect}, we have
$S^n=W^n+(\tau/2)\Pzero\Fh(W^n)+\kappa_W^n$.
Subtracting the numerical inner stage~\eqref{eq:scheme-intro1}
from this identity and using~\eqref{eq:generic-error}, we obtain
\begin{equation}
 \xi^{n,1}=\xi^n+\frac{\tau}{2}\Pzero
      \bigl(\Fh(W^n)-\Fh(u_h^n)\bigr)+\kappa_W^n.
 \label{eq:nonlinear-inner-difference}
\end{equation}
Insert \eqref{eq:Q-definition} to obtain \eqref{eq:generic-inner}.
Likewise, \eqref{eq:step-defect} and the outer stage yield
$\xi^{n+1}=\xi^n+\tau \Lhn\xi^{n,1}+\tau q_1^n+d_W^n$.
Substituting \eqref{eq:generic-inner} proves
\eqref{eq:generic-recurrence}.
\end{proof}

The choice of $W^n$ in Section~\ref{sec:nonlinear-W} eliminates
$\kappa_W^n$ from both~\eqref{eq:generic-inner}
and~\eqref{eq:generic-recurrence}. We estimate
$d_W^n$ independently of the numerical error in
Section~\ref{sec:nonlinear-defect} and bound $q_0^n$ and $q_1^n$
in terms of $\xi^n$ in Section~\ref{sec:nonlinear-q}.

\subsubsection{Estimates for the frozen operator and the numerical flux}
\label{sec:nonlinear-remainders}

We use Lemma~\ref{lem:flux} to construct $W^n$ in
Proposition~\ref{prop:nonlinear-W}. Lemma~\ref{lem:nonlinear-Q}
bounds the remainder $\Qhn(z,y)$ both for the projection error
$U^{n,1}-S^n$ in Proposition~\ref{prop:nonlinear-defect} and
for the discrete errors $\xi^n$ and $\xi^{n,1}$ in
Proposition~\ref{prop:nonlinear-q}.

\begin{lemma}[Uniform frozen linear estimates]
\label{lem:frozen-estimates}
Under the assumptions of Theorem~\ref{thm:nonlinear-error}, let
$\Ph=\PG{a^0}$. For sufficiently small $h$ and $\tau/h$,
\begin{align}
 \norm{\Rhn w_h}^2&\le(1+C\tau)\norm{w_h}^2,\qquad w_h\in\Vh,
 \label{eq:frozen-stability}\\
 \norm{\Lhn w_h}&\le Ch^{-1}\norm{w_h},\qquad w_h\in\Vh,
 \label{eq:frozen-inverse}\\
 \norm{\Lhn(\Idop-\Ph)z}&\le Ch^2\norm{z}_{H^2(\Omh)},
 \qquad z\in H^2(\Omh).
 \label{eq:frozen-projection}
\end{align}
All constants are independent of the time index $n$.
\end{lemma}
\begin{proof}
The regularity bound, the bounded derivatives of $f$, and
$H^2\hookrightarrow W^{1,\infty}$ give a uniform $W^{1,\infty}$ bound
for $a^n$.  Theorem~\ref{thm:stability} therefore gives
\eqref{eq:frozen-stability}.  The inverse estimate follows from
\eqref{eq:L-inverse} and the bounded coefficient perturbation in the
proof of that theorem. Since $\PG{a^n}=\Ph$ by
Lemma~\ref{lem:sonic} and Proposition~\ref{prop:projection},
\eqref{eq:projection-residual} with $a=a^n$ gives
\eqref{eq:frozen-projection} uniformly in $n$.
\end{proof}
Li et al.~\cite[equation~(3.13)]{LZMWZ2020} observed that
$m(p,q)=|f'(c)|+O(h)$ when both traces $p$ and $q$ are within
$O(h)$ of the exact interface value $c$. Here we also need to
estimate the difference between numerical fluxes evaluated at
two pairs of traces. The following lemma collects the required
estimates, which we prove in Appendix~\ref{app:flux}.

\begin{lemma}[Local flux estimates]
\label{lem:flux}
If $f$ is $C^2$ on a neighborhood of $K$, then $m$ and
$\widehat f$ are Lipschitz on $K\times K$.
In particular,
\begin{equation}
 |m(p,q)-m(r,s)|\le C\max\{|p-r|,|q-s|\}.
 \label{eq:m-Lipschitz}
\end{equation}
For $c,z^\pm,y^\pm\in K$, set $e^\pm=z^\pm-y^\pm$.
If all four traces are within $C_0h$ of $c$, then
\begin{equation}
 \begin{split}
 \bigl|\widehat f(z^-,z^+)-\widehat f(y^-,y^+)
  -\bigl(f'(c)\{e\}-(\vartheta f'(c)+\mu|f'(c)|)[e]\bigr)\bigr|
 \le Ch\bigl(|e^-|+|e^+|\bigr).
 \end{split}
 \label{eq:flux-frozen-remainder}
\end{equation}
Let $z,y\in H^1(\Omh)$ take values in $K$. Then the cell-average operator $\Fzero=\Pzero\Fh$ satisfies
\begin{align}
 \norm{\Fzero(z)-\Fzero(y)}
 &\le Ch^{-\frac{1}{2}}\norm{z-y}_{\Gamh},
 \label{eq:Phi-trace}\\
 \norm{\Fzero(z)-\Fzero(y)}
 &\le Ch^{-1}\norm{z-y}\quad\text{if }z-y\in\Vh.
 \label{eq:Phi-polynomial}
\end{align}
The constants are independent of the choice of states.
In~\eqref{eq:flux-frozen-remainder}, $C$ may also depend on $C_0$.
\end{lemma}

The next lemma uses the frozen-linearization argument of
\cite[Lemma 3.1]{AXSZ2022}.  Its two-input form, including broken
nonpolynomial differences, is proved here.
\begin{lemma}[A remainder estimate for both discrete and projection errors]
\label{lem:nonlinear-Q}
Suppose that $z,y\in H^1(\Omh)$ satisfy
\begin{equation}
 \norm{z-u^n}_{L^\infty}+\norm{y-u^n}_{L^\infty}\le C_0h.
 \label{eq:remainder-proximity}
\end{equation}
For sufficiently small $h$ and every $v_h\in\Vh$,
the remainder \eqref{eq:Q-definition} satisfies
\begin{equation}
 |(\Qhn(z,y),v_h)|
 \le Ch\left(\norm{z-y}\norm{(v_h)_x}
       +\norm{z-y}_{\Gamh}\norm{v_h}_{\Gamh}\right).
 \label{eq:Q-weak}
\end{equation}
Consequently,
\begin{equation}
 \norm{\Qhn(z,y)}\le C\norm{z-y}_{*,h},\qquad
 \norm{\Qhn(z,y)}\le C\norm{z-y}\quad\text{if }z-y\in\Vh.
 \label{eq:Q-strong}
\end{equation}
\end{lemma}
\begin{proof}
Substituting~\eqref{eq:nonlinear-DG} and~\eqref{eq:nonlinear-frozen-DG}
into~\eqref{eq:Q-definition} gives
\begin{equation}
 (\Qhn(z,y),v_h)
 =\sum_j\int_{I_j}\bigl(f(z)-f(y)-a^n(z-y)\bigr)(v_h)_x\,\mathrm{d}x
  +\sum_j R_{j+\frac{1}{2}}[v_h]_{j+\frac{1}{2}},
 \label{eq:remainder-weak-form}
\end{equation}
where
\begin{equation}
 \begin{aligned}
 R_{j+\frac{1}{2}}
 ={}&\widehat f(z^-_{j+\frac{1}{2}},z^+_{j+\frac{1}{2}})
  -\widehat f(y^-_{j+\frac{1}{2}},y^+_{j+\frac{1}{2}}) -a^n_{j+\frac{1}{2}}\{z-y\}_{j+\frac{1}{2}}
  +\alpha^n_{j+\frac{1}{2}}[z-y]_{j+\frac{1}{2}}.
 \end{aligned}
 \label{eq:interface-remainder}
\end{equation}
Since $|(1-s)y+sz-u^n|\le C_0h$ for $0\le s\le1$, the fundamental
theorem of calculus gives
\begin{equation}
 \begin{aligned}
 |f(z)-f(y)-a^n(z-y)|
 &=|z-y|\left|\int_0^1
   \bigl(f'((1-s)y+sz)-f'(u^n)\bigr)\,\mathrm{d}s\right| \le Ch|z-y|.
 \end{aligned}
 \label{eq:volume-remainder-bound}
\end{equation}
At each interface $x_{j+1/2}$, all four traces of $z$ and $y$
are within $C_0h$ of $c=u^n(x_{j+1/2})$.
Hence, by~\eqref{eq:frozen-coefficient}
and~\eqref{eq:flux-frozen-remainder},
\begin{equation}
 |R_{j+\frac{1}{2}}|
 \le Ch\bigl(
 |z^-_{j+\frac{1}{2}}-y^-_{j+\frac{1}{2}}|
 +|z^+_{j+\frac{1}{2}}-y^+_{j+\frac{1}{2}}|
 \bigr).
 \label{eq:interface-remainder-bound}
\end{equation}
Applying the Cauchy--Schwarz inequality to the volume and
interface terms gives~\eqref{eq:Q-weak}.
The inverse estimates~\eqref{eq:inverse} applied to $v_h$
yield the first bound in~\eqref{eq:Q-strong}.
If $z-y\in\Vh$, we further have
$\norm{z-y}_{*,h}\le C\norm{z-y}$, which gives the second bound.
\end{proof}

The first estimate in \eqref{eq:Q-strong} is needed when $z-y$ is a
projection error of a smooth function.  The second is used for the numerical error.
Thus no inverse inequality is applied to a nonpolynomial error.
\subsubsection{Elimination of the stage mismatch\texorpdfstring{ $\kappa_W^n$}{}}
\label{sec:nonlinear-W}

Define the nonlinear inner-stage map by
\begin{equation}
 \Tstage(w)=w+\frac{\tau}{2}\Pzero\Fh(w).
 \label{eq:stage-map}
\end{equation}
By~\eqref{eq:stage-defect}, we have
$\kappa_W^n=S^n-\Tstage(W^n)$. To eliminate the stage mismatch,
we therefore seek $W^n\in\Vh$ satisfying
\begin{equation}
 \Tstage(W^n)=S^n
 =\Ph\left(u^n+\frac{\tau}{2}u_t^n\right).
 \label{eq:matching}
\end{equation}
We write $W^n=\Pstar{f}[u^n]$ for the locally unique solution
of~\eqref{eq:matching} constructed in
Proposition~\ref{prop:nonlinear-W}. Since $\Fzero$ takes values
in $\Vzero$, the matching condition is equivalent to
\begin{equation}
 \Pperp W^n=\Pperp S^n,\qquad
 \Pzero W^n+\frac{\tau}{2}\Fzero(W^n)=\Pzero S^n.
 \label{eq:nonlinear-W-operator}
\end{equation}
Thus $S^n$ fixes the slopes of $W^n$, and only the cell averages
remain to be determined. We first combine these slopes with the
cell averages of $u^n$.

Applying Lemma~\ref{lem:stage-center} with $(z,g)=(u^n,u_t^n)$
and the fixed projection $\Ph=\PG{a^0}$ gives
\begin{equation}
 V^n=\Pzero u^n+\Pperp S^n=S^n-\frac{\tau}{2}\Pzero u_t^n,
 \qquad \zeta^n=V^n-u^n.
 \label{eq:nonlinear-center}
\end{equation}
By~\eqref{eq:zeta-general}, \eqref{eq:regularity}, and
$\tau\le\lambda_0h$, we have
\begin{equation}
 \norm{\zeta^n}_{*,h}\le Ch^2,\qquad
     \norm{\zeta^n}_{L^\infty}\le Ch^{\frac{3}{2}}.
 \label{eq:center-size}
\end{equation}
Since $\Ph$ is fixed, the linearity in Lemma~\ref{lem:stage-center}
allows us to apply~\eqref{eq:zeta-general} to
$(z,g)=(u^{n+1}-u^n,u_t^{n+1}-u_t^n)$.
Both differences have $H^2$ norm at most $\tau M_T$
by~\eqref{eq:regularity}, so
\begin{equation}
 \norm{\zeta^{n+1}-\zeta^n}_{*,h}\le C\tau h^2,
      \qquad t_{n+1}\le T.
 \label{eq:center-time}
\end{equation}

By~\eqref{eq:nonlinear-W-operator} and~\eqref{eq:nonlinear-center},
$\Pperp W^n=\Pperp V^n$. We therefore seek a correction to the
cell averages of $V^n$ of the form
\begin{equation}
 W^n=V^n+\delta^n,\qquad \delta^n\in\Vzero.
 \label{eq:nonlinear-correction}
\end{equation}
Since $\Pzero V^n=\Pzero u^n$ and
$\Pzero S^n=\Pzero u^n+(\tau/2)\Fzero(u^n)$
by~\eqref{eq:nonlinear-center} and~\eqref{eq:consistency},
the second equation in~\eqref{eq:nonlinear-W-operator} gives
$\delta^n=(\tau/2)[\Fzero(u^n)-\Fzero(V^n+\delta^n)]$.
Adding and subtracting $(\tau/2)\Fzero(V^n)$ yields
\begin{equation}
 \delta^n+\frac{\tau}{2}
       \bigl[\Fzero(V^n+\delta^n)-\Fzero(V^n)\bigr]
 =r^n,\qquad
 r^n=\frac{\tau}{2}\bigl[\Fzero(u^n)-\Fzero(V^n)\bigr].
 \label{eq:nonlinear-delta}
\end{equation}

\begin{proposition}[Local nonlinear stage matching]
\label{prop:nonlinear-W}
Under the assumptions of Theorem~\ref{thm:nonlinear-error}, there are
constants $R,h_0,\lambda_0>0$ such that, for
$h\le h_0$ and $\tau/h\le\lambda_0$, equation
\eqref{eq:nonlinear-delta} has a unique solution in
$\{\delta\in\Vzero:\norm{\delta}\le Rh^2\}$.
The resulting reference $W^n=\Pstar{f}[u^n]$ satisfies the exact matching
condition \eqref{eq:matching}, and hence
\begin{equation}
 \kappa_W^n=0.
 \label{eq:nonlinear-kappa-zero}
\end{equation}
It also satisfies
\begin{equation}
 \norm{W^n-u^n}_{*,h}\le Ch^2,
 \qquad
 \norm{W^n-u^n}_{L^\infty}\le Ch^{\frac{3}{2}}.
 \label{eq:nonlinear-W-approx}
\end{equation}
\end{proposition}
\begin{proof}
Assume first that $\tau/h\le1$.
For small $h$, we apply~\eqref{eq:Phi-trace} to $u^n$ and $V^n$.
Using~\eqref{eq:norm-star} and~\eqref{eq:center-size}, we obtain
\begin{equation}
 \norm{r^n}\le C\tau h^{-\frac{1}{2}}\norm{\zeta^n}_{\Gamh}
 \le C\tau h\le C_rh^2.
 \label{eq:r-estimate}
\end{equation}
Fix $R\ge2C_r$. On the closed ball
$B_{Rh^2}=\{\delta\in\Vzero:\norm{\delta}\le Rh^2\}$,
define the fixed-point map
\begin{equation}
 \Ghn(\delta)=r^n-\frac{\tau}{2}
     \bigl[\Fzero(V^n+\delta)-\Fzero(V^n)\bigr].
 \label{eq:correction-map}
\end{equation}
For $\delta\in B_{Rh^2}$, \eqref{eq:inverse} and~\eqref{eq:center-size}
give $\norm{V^n+\delta-u^n}_{L^\infty}\le C(1+R)h^{3/2}$.
Since $R$ is fixed, $V^n+\delta$ takes values in $K$
throughout the ball for sufficiently small $h$.
Thus~\eqref{eq:Phi-polynomial} gives
\begin{equation}
 \norm{\Ghn(\delta_1)-\Ghn(\delta_2)}
 \le C\frac{\tau}{h}\norm{\delta_1-\delta_2}.
 \label{eq:correction-contraction}
\end{equation}
Choose $\lambda_0$ in $(0,1]$ sufficiently small so that the contraction
factor is at most $1/2$. Since $\Ghn(0)=r^n$, we have for every
$\delta\in B_{Rh^2}$
\begin{equation}
 \norm{\Ghn(\delta)}
 \le \norm{r^n}+\frac{1}{2}\norm{\delta}
 \le \left(C_r+\frac{R}{2}\right)h^2
 \le Rh^2.
 \label{eq:correction-self-map}
\end{equation}
Thus $\Ghn$ is a contraction from $B_{Rh^2}$ into itself.
The Banach fixed-point theorem yields the existence and
uniqueness of $\delta^n$ in $B_{Rh^2}$.
Since \eqref{eq:nonlinear-delta} is equivalent to \eqref{eq:matching},
the reference satisfies $\kappa_W^n=0$ by \eqref{eq:stage-defect}.

Finally, since $\delta^n\in B_{Rh^2}\subset\Vzero$,
the inverse estimates~\eqref{eq:inverse} give
\begin{equation}
 \norm{\delta^n}_{*,h}\le C\norm{\delta^n}\le Ch^2,
 \qquad
 \norm{\delta^n}_{L^\infty}
 \le Ch^{-\frac{1}{2}}\norm{\delta^n}
 \le Ch^{\frac{3}{2}}.
 \label{eq:correction-inverse-bounds}
\end{equation}
Recalling that $W^n-u^n=\zeta^n+\delta^n$ by
\eqref{eq:nonlinear-center} and~\eqref{eq:nonlinear-correction},
we obtain~\eqref{eq:nonlinear-W-approx} from the above estimates
and~\eqref{eq:center-size}.
\end{proof}

\subsubsection{Estimate of the outer-step defect\texorpdfstring{ $d_W^n$}{}}
\label{sec:nonlinear-defect}

As in Section~\ref{sec:linear-defect}, we bound $d_W^n$ by estimating
the time increment of $e_W^n = W^n-u^n$, the explicit-midpoint truncation
error, and the effect of replacing $U^{n,1}$ by $S^n$ in the final update.

\paragraph{Time increment of the reference error.}
\label{sec:nonlinear-time}
The proof of~\eqref{eq:linear-W-time} uses the linearity of
$\Pstar{a}$. For the nonlinear problem, suppose the exact interface
value changes by $O(\tau)$ while the trace errors $e^-$ and $e^+$
remain fixed. A direct Lipschitz estimate gives only $O(\tau)$ for
the change in the flux error. The next lemma sharpens this bound
to $O(\tau)(|e^-|+|e^+|)$ and accounts separately for changes in
the trace errors.

\begin{lemma}[Flux increment about a continuous state]
\label{lem:continuous-increment}
For $e=(e^-,e^+)$, define $|e|_1=|e^-|+|e^+|$ and
\begin{equation}
 B_f(c;e)=\widehat f(c+e^-,c+e^+)-f(c).
 \label{eq:B-increment}
\end{equation}
Suppose $c_0,c_1\in K$ and
$c_i+e_j^\pm\in K$ for $i,j\in\{0,1\}$.  Then
\begin{equation}
 |B_f(c_1;e_1)-B_f(c_0;e_0)|
 \le C\left(|e_1-e_0|_1+|c_1-c_0|\,|e_0|_1\right).
 \label{eq:continuous-increment}
\end{equation}
\end{lemma}
\begin{proof}
Adding and subtracting $B_f(c_1;e_0)$ and using the Lipschitz
continuity of $\widehat f$ in Lemma~\ref{lem:flux}, we obtain
\begin{equation}
 |B_f(c_1;e_1)-B_f(c_0;e_0)|
 \le C|e_1-e_0|_1+|B_f(c_1;e_0)-B_f(c_0;e_0)|.
 \label{eq:flux-increment-splitting}
\end{equation}
To estimate the second term, recall from~\eqref{eq:B-increment}
and~\eqref{eq:gllf} that
\begin{equation}
 \begin{aligned}
 B_f(c;e_0)
 ={}&\left(\frac{1}{2}+\vartheta\right)
       \bigl(f(c+e_0^-)-f(c)\bigr)
     +\left(\frac{1}{2}-\vartheta\right)
       \bigl(f(c+e_0^+)-f(c)\bigr)\\
 &\quad-\mu m(c+e_0^-,c+e_0^+)(e_0^+-e_0^-).
 \end{aligned}
 \label{eq:flux-error-expansion}
\end{equation}
For $r=e_0^-$ or $e_0^+$, applying the mean value theorem twice gives
\begin{equation}
 \begin{aligned}
 &\bigl|f(c_1+r)-f(c_1)-(f(c_0+r)-f(c_0))\bigr| \le\norm{f''}_{L^\infty(K)}|c_1-c_0|\,|r|.
 \end{aligned}
 \label{eq:flux-shift-bound}
\end{equation}
In the last term, the factor $e_0^+-e_0^-$ is independent of $c$.
Since both arguments of $m$ change by $c_1-c_0$,
\eqref{eq:m-Lipschitz} gives
\begin{equation}
 \bigl|m(c_1+e_0^-,c_1+e_0^+)
       -m(c_0+e_0^-,c_0+e_0^+)\bigr|
 \le C|c_1-c_0|.
 \label{eq:wavespeed-shift-bound}
\end{equation}
Combining these estimates and using $|e_0^+-e_0^-|\le |e_0|_1$,
we obtain
\begin{equation}
 |B_f(c_1;e_0)-B_f(c_0;e_0)|
 \le C|c_1-c_0|\,|e_0|_1,
 \label{eq:fixed-trace-increment}
\end{equation}
which proves~\eqref{eq:continuous-increment}.
\end{proof}

\begin{proposition}[Nonlinear temporal approximation estimate]
\label{prop:nonlinear-time}
Under the assumptions of Theorem~\ref{thm:nonlinear-error},
let $W^n$ be constructed in Proposition~\ref{prop:nonlinear-W}.
After possibly reducing $h_0$ and $\lambda_0$, we have
\begin{equation}
 \norm{e_W^{n+1}-e_W^n}_{*,h}
 \le C\tau h^2,\qquad t_{n+1}\le T.
 \label{eq:nonlinear-time}
\end{equation}
\end{proposition}
\begin{proof}
Write $\Dtime z^n=z^{n+1}-z^n$ and define the interface
flux differences $F^n=\{F^n_{j+1/2}\}_{j=1}^N$ by
\begin{equation}
 \begin{aligned}
 F^n_{j+\frac{1}{2}}
 &:=\widehat f\bigl((W^n)^-_{j+\frac{1}{2}},
                    (W^n)^+_{j+\frac{1}{2}}\bigr)
    -f\bigl(u^n(x_{j+\frac{1}{2}})\bigr)\\
 &=B_f\bigl(u^n(x_{j+\frac{1}{2}});
       \bigl((e_W^n)^-_{j+\frac{1}{2}},
             (e_W^n)^+_{j+\frac{1}{2}}\bigr)\bigr).
 \end{aligned}
 \label{eq:interface-flux-error}
\end{equation}
Testing~\eqref{eq:nonlinear-DG} with cell indicators and
using~\eqref{eq:nonlinear-delta}, we obtain
\begin{equation}
 \delta^n=-\frac{\tau}{2}
 \bigl[\Fzero(W^n)-\Fzero(u^n)\bigr]
 =-\frac{\tau}{2}\Dh F^n.
 \label{eq:delta-continuous-base}
\end{equation}

By~\eqref{eq:nonlinear-W-approx}, the trace errors at both
time levels are $O(h^{3/2})$, so all the sums $c_i+e_j^\pm$ in
Lemma~\ref{lem:continuous-increment} lie in $K$ for small $h$.
Applying~\eqref{eq:continuous-increment} at each interface gives
\begin{equation}
 \begin{aligned}
 \norm{\Dtime F^n}_{\ell^2(\Gamh)}
 &\le C\bigl(\norm{\Dtime e_W^n}_{\Gamh}
       +\norm{\Dtime u^n}_{L^\infty}\norm{e_W^n}_{\Gamh}\bigr) \le Ch^{-\frac{1}{2}}
       \bigl(\norm{\Dtime e_W^n}_{*,h}+\tau h^2\bigr),
 \end{aligned}
 \label{eq:flux-error-increment}
\end{equation}
where we used~\eqref{eq:norm-star},
\eqref{eq:nonlinear-W-approx}, and
$\norm{\Dtime u^n}_{L^\infty}\le C\tau$.

Since $e_W^n=\zeta^n+\delta^n$ and $\Dtime\delta^n\in\Vzero$,
by~\eqref{eq:inverse}, \eqref{eq:center-time},
\eqref{eq:delta-continuous-base}, and~\eqref{eq:flux-difference},
we have
\begin{equation}
 \begin{aligned}
 \norm{\Dtime e_W^n}_{*,h}
 &\le \norm{\Dtime\zeta^n}_{*,h}
      +C\norm{\Dtime\delta^n}\\
 &\le C\tau h^2+C\tau h^{-\frac{1}{2}}
       \norm{\Dtime F^n}_{\ell^2(\Gamh)}\\
 &\le C\tau h^2+C\frac{\tau}{h}
       \bigl(\norm{\Dtime e_W^n}_{*,h}+\tau h^2\bigr).
 \end{aligned}
 \label{eq:temporal-absorption}
\end{equation}
Choosing $\lambda_0$ sufficiently small so that
$C\tau/h\le 1/2$ and absorbing the corresponding term
into the left-hand side proves~\eqref{eq:nonlinear-time}.
\end{proof}

\paragraph{Temporal local truncation and the defect bound.}

\begin{lemma}[Local truncation error of the explicit midpoint rule]
\label{lem:nonlinear-midpoint}
Under the assumptions of Theorem~\ref{thm:nonlinear-error}, $U^{n,1}$ in~\eqref{eq:nonlinear-predictor} satisfies
\begin{equation}
 r_{\mathrm{mid},f}^n:=u^{n+1}-u^n-\tau\F_f(U^{n,1}),
 \qquad \norm{r_{\mathrm{mid},f}^n}\le C\tau^3,
 \label{eq:nonlinear-midpoint-bound}
\end{equation}
for $t_{n+1}\le T$ and sufficiently small $\tau$.
\end{lemma}
\begin{proof}
Let $\bar u=u(\cdot,t_n+\tau/2)$. By~\eqref{eq:nonlinear-predictor},
$U^{n,1}=u^n+(\tau/2)u_t^n$. Taylor's formula in time and the
bound on $u_{tt}$ in~\eqref{eq:regularity} give
$\norm{U^{n,1}-\bar u}_{H^1}\le M_T\tau^2/8$.
Since $H^1(\Omega)\hookrightarrow L^\infty(\Omega)$ and $f$ is
$C^2$ near the range of $u$, we have
$|f'(U^{n,1})-f'(\bar u)|\le C|U^{n,1}-\bar u|$ for small $\tau$.
Using $\F_f(z)=-f'(z)z_x$ and $\norm{\bar u_x}_{L^\infty}\le CM_T$,
we obtain
\begin{equation}
 \begin{aligned}
 \norm{\F_f(U^{n,1})-\F_f(\bar u)}
 &\le C\norm{(U^{n,1}-\bar u)_x}
      +C\norm{\bar u_x}_{L^\infty}\norm{U^{n,1}-\bar u}\\
 &\le C\norm{U^{n,1}-\bar u}_{H^1}\le C\tau^2.
 \end{aligned}
 \label{eq:midpoint-taylor-remainder}
\end{equation}
Applying the midpoint rule to
$u^{n+1}-u^n=\int_{t_n}^{t_{n+1}}u_t(t)\,\mathrm{d}t$ and using the bound
on $u_{ttt}$ in~\eqref{eq:regularity}, we obtain
$\norm{u^{n+1}-u^n-\tau u_t(t_n+\tau/2)}\le M_T\tau^3/24$.
Since $u_t(t_n+\tau/2)=\F_f(\bar u)$, the triangle inequality
and~\eqref{eq:midpoint-taylor-remainder} yield~\eqref{eq:nonlinear-midpoint-bound}.
\end{proof}

\begin{proposition}[Nonlinear projected-stage and reference defects]
\label{prop:nonlinear-defect}
Under the assumptions of Theorem~\ref{thm:nonlinear-error}, let
$S^n=\Ph U^{n,1}$ and $W^n=\Pstar{f}[u^n]$.
If $h$ and $\tau/h$ are sufficiently small, then for $t_{n+1}\le T$ we have
\begin{equation}
 \norm{\Fh(U^{n,1})-\Fh(S^n)}\le Ch^2,
 \qquad
 \norm{d_W^n}\le C\tau(h^2+\tau^2).
 \label{eq:nonlinear-defect}
\end{equation}
\end{proposition}
\begin{proof}
Set $\eta^{n,1}=U^{n,1}-S^n$.
By Proposition~\ref{prop:projection},
$\norm{\eta^{n,1}}_{*,h}\le Ch^2$ and
$\norm{\eta^{n,1}}_{L^\infty}\le Ch^{3/2}$.
Moreover,
$\norm{U^{n,1}-u^n}_{L^\infty}\le C\tau$ and hence
$\norm{S^n-u^n}_{L^\infty}\le C(\tau+h^{3/2})\le Ch$.
Thus $U^{n,1}$ and $S^n$ satisfy~\eqref{eq:remainder-proximity}.
By~\eqref{eq:Q-definition},
\begin{equation}
 \Fh(U^{n,1})-\Fh(S^n)
 =\Lhn\eta^{n,1}+\Qhn(U^{n,1},S^n).
 \label{eq:nonlinear-stage-splitting}
\end{equation}
By~\eqref{eq:frozen-projection}, $\norm{\Lhn\eta^{n,1}}\le Ch^2$.
The first bound in~\eqref{eq:Q-strong} gives
$\norm{\Qhn(U^{n,1},S^n)}\le C\norm{\eta^{n,1}}_{*,h}\le Ch^2$.
This proves the first estimate in~\eqref{eq:nonlinear-defect}.

Since $U^{n,1}$ is continuous and periodic, integration by parts
in~\eqref{eq:nonlinear-DG} gives $\Fh(U^{n,1})=\Pone\F_f(U^{n,1})$.
As in~\eqref{eq:linear-defect-decomposition}, we add and subtract
$\tau\Fh(U^{n,1})$ in~\eqref{eq:step-defect} and
use~\eqref{eq:nonlinear-midpoint-bound} to obtain for every $v_h\in\Vh$
\begin{equation}
 \begin{aligned}
 (d_W^n,v_h)
 &=(e_W^{n+1}-e_W^n,v_h)+(r_{\mathrm{mid},f}^n,v_h) +\tau\bigl(\Fh(U^{n,1})-\Fh(S^n),v_h\bigr).
 \end{aligned}
 \label{eq:nonlinear-defect-decomposition}
\end{equation}
By~\eqref{eq:nonlinear-time}, \eqref{eq:nonlinear-midpoint-bound},
and the first estimate in~\eqref{eq:nonlinear-defect}, the three
terms are bounded by $C\tau h^2\norm{v_h}$, $C\tau^3\norm{v_h}$,
and $C\tau h^2\norm{v_h}$, respectively. Taking the supremum over
$\norm{v_h}=1$ gives the bound on $d_W^n$ independently of the
numerical error.
\end{proof}

\subsubsection{Nonlinear remainders and the one-step error estimate}
\label{sec:nonlinear-q}

We now specialize the general remainder estimate to the two discrete
errors in \eqref{eq:generic-error}.  We use the bound on $q_0^n$ to
estimate the inner-stage error and verify~\eqref{eq:remainder-proximity}
for $S^n$ and $u_h^{n,1}$. We can then estimate $q_1^n$.

\begin{proposition}[Bounds for the nonlinear remainders]
\label{prop:nonlinear-q}
Under the assumptions of Theorem~\ref{thm:nonlinear-error}, use the
reference constructed in Proposition~\ref{prop:nonlinear-W}.
Suppose $t_{n+1}\le T$ and $\norm{\xi^n}\le h^{3/2}$.
For sufficiently small $h$ and $\tau/h$, we have
\begin{equation}
 \norm{\xi^{n,1}}\le C\norm{\xi^n},\qquad
 \norm{\xi^{n,1}}_{L^\infty}\le Ch.
 \label{eq:stage-error-control}
\end{equation}
The nonlinear remainders satisfy
\begin{align}
 \norm{q_0^n}+\norm{q_1^n}&\le C\norm{\xi^n},
 \label{eq:nonlinear-q-size}\\
 \left\|\frac{\tau^2}{2}\Lhn\Pzero q_0^n+\tau q_1^n\right\|
 &\le C\tau\norm{\xi^n}.
 \label{eq:nonlinear-q-contribution}
\end{align}
The constants are independent of $n$, $h$, and $\tau$.
\end{proposition}
\begin{proof}
The inverse inequality and \eqref{eq:nonlinear-W-approx} imply
\begin{equation}
 \norm{u_h^n-u^n}_{L^\infty}\le Ch.
 \label{eq:bootstrap-infty}
\end{equation}
Since $\kappa_W^n=0$, the inner-stage identity
\eqref{eq:generic-inner} and Lemma~\ref{lem:nonlinear-Q}
applied to $W^n$ and $u_h^n$ give
\begin{equation}
 \xi^{n,1}=\left(\Idop+\frac{\tau}{2}\Pzero \Lhn\right)\xi^n
            +\frac{\tau}{2}\Pzero q_0^n,
 \qquad \norm{q_0^n}\le C\norm{\xi^n}.
 \label{eq:nonlinear-inner}
\end{equation}
The frozen inverse estimate \eqref{eq:frozen-inverse} and bounded CFL
give the $L^2$ estimate in \eqref{eq:stage-error-control}; the $L^\infty$
estimate then follows by the polynomial inverse inequality.
Recalling $\xi^{n,1}=S^n-u_h^{n,1}$ and using
\eqref{eq:stage-error-control} and the estimate for
$S^n-u^n$ in the proof of Proposition~\ref{prop:nonlinear-defect},
we obtain $\norm{u_h^{n,1}-u^n}_{L^\infty}
 \le \norm{\xi^{n,1}}_{L^\infty}
    +\norm{S^n-u^n}_{L^\infty}
 \le Ch$.
Applying Lemma~\ref{lem:nonlinear-Q} to $S^n$ and $u_h^{n,1}$
now yields
\begin{equation}
 \norm{q_1^n}\le C\norm{\xi^{n,1}}\le C\norm{\xi^n}.
 \label{eq:q1-bound}
\end{equation}

These estimates give \eqref{eq:nonlinear-q-size}.  To obtain the
bound in the form needed by the outer error equation, use the frozen
inverse estimate and the CFL restriction:
\begin{equation}
 \frac{\tau^2}{2}\norm{\Lhn\Pzero q_0^n}
 \le C\tau^2h^{-1}\norm{q_0^n}
 \le C\tau\norm{\xi^n}.
 \label{eq:nonlinear-inner-contribution}
\end{equation}
Combining this with \eqref{eq:q1-bound} proves
\eqref{eq:nonlinear-q-contribution}.
\end{proof}

We now combine the bounds on the remainders and the outer-step
defect with the stability estimate~\eqref{eq:frozen-stability}.

\begin{proposition}[Nonlinear one-step error estimate]
\label{prop:nonlinear-step}
Under the assumptions of Theorem~\ref{thm:nonlinear-error}, use the
stage-matching reference constructed in Proposition~\ref{prop:nonlinear-W}.
Suppose $t_{n+1}\le T$ and $\norm{\xi^n}\le h^{3/2}$.
For sufficiently small $h$ and $\tau/h$, the outer error satisfies
\begin{align}
 \xi^{n+1}&=\Rhn\xi^n+\rho^n,\qquad
 \rho^n=\frac{\tau^2}{2}\Lhn\Pzero q_0^n+\tau q_1^n+d_W^n,
 \label{eq:nonlinear-recurrence}\\
 \norm{\rho^n}&\le C\tau\bigl(\norm{\xi^n}+h^2+\tau^2\bigr),
 \label{eq:rho-bound}\\
 \norm{\xi^{n+1}}^2
 &\le(1+C\tau)\norm{\xi^n}^2+C\tau(h^4+\tau^4).
 \label{eq:nonlinear-energy}
\end{align}
The constants do not depend on $n$, $h$, or $\tau$.
\end{proposition}
\begin{proof}
Since $\kappa_W^n=0$, Proposition~\ref{prop:generic}
gives~\eqref{eq:nonlinear-recurrence}. Combining the remainder
bound~\eqref{eq:nonlinear-q-contribution} in
Proposition~\ref{prop:nonlinear-q} with the defect estimate in
Proposition~\ref{prop:nonlinear-defect} yields~\eqref{eq:rho-bound}.

As in~\eqref{eq:linear-energy}, Young's inequality gives
\begin{equation}
 \norm{\xi^{n+1}}^2
 \le(1+\tau)\norm{\Rhn\xi^n}^2
       +(1+\tau^{-1})\norm{\rho^n}^2.
 \label{eq:nonlinear-young}
\end{equation}
Using~\eqref{eq:frozen-stability} and~\eqref{eq:rho-bound} gives
\eqref{eq:nonlinear-energy} after absorbing $C\tau\norm{\xi^n}^2$
into the growth factor.
\end{proof}

\subsubsection{Global error bound}
\label{sec:bootstrap}

\begin{proof}[Proof of Theorem~\ref{thm:nonlinear-error}]
We prove
\begin{equation}
 \norm{\xi^m}\le h^{\frac{3}{2}},\qquad 0\le m\le n,
 \label{eq:bootstrap}
\end{equation}
by induction. Since $u_h^0=\Ph u_0$, \eqref{eq:projection-estimate}
and~\eqref{eq:nonlinear-W-approx} give
$\norm{\xi^0}\le\norm{W^0-u_0}+\norm{u_0-\Ph u_0}
\le Ch^2\le h^{3/2}$ for small $h$.
Suppose \eqref{eq:bootstrap} holds through level $n$ and $t_{n+1}\le T$.
By Proposition~\ref{prop:nonlinear-step}, \eqref{eq:nonlinear-energy}
holds for steps $0,\ldots,n$. Applying Lemma~\ref{lem:gronwall} gives
\begin{equation}
 \norm{\xi^{n+1}}\le C(h^2+\tau^2)
                   \le C(1+\lambda_0^2)h^2.
 \label{eq:bootstrap-induction}
\end{equation}
Choose $h_0$ so that $C(1+\lambda_0^2)h_0^{1/2}\le1$.
Then $\norm{\xi^{n+1}}\le h^{3/2}$, closing the induction.

The preceding bound on $\xi^{n+1}$ is therefore valid at every
step with $t_{n+1}\le T$. Together with the initial estimate, it yields
\begin{equation}
 \max_{0\le n\tau\le T}\norm{\xi^n}\le C(h^2+\tau^2).
 \label{eq:nonlinear-discrete-error}
\end{equation}
On the other hand, by~\eqref{eq:nonlinear-W-approx} in
Proposition~\ref{prop:nonlinear-W}, we have
$\norm{e_W^n}\le Ch^2$ uniformly in $n$.
Recalling the error splitting~\eqref{eq:generic-error},
we obtain
\begin{equation}
 \norm{u^n-u_h^n}
 \le \norm{\xi^n}+\norm{e_W^n}
 \le C(h^2+\tau^2).
 \label{eq:nonlinear-error-splitting-bound}
\end{equation}
Taking the maximum over all $t_n\le T$
proves~\eqref{eq:nonlinear-result}.
\end{proof}

\begin{remark}[Choice of the initial approximation]
\label{rem:initial-approximation}
The error estimates in Theorems~\ref{thm:linear-error}
and~\ref{thm:nonlinear-error} remain valid for any $u_h^0\in\Vh$
satisfying $\norm{u_0-u_h^0}\le C_0h^2$, where $C_0$ is independent
of $h$ and $\tau$. Indeed, in both proofs the choice of $u_h^0$
enters only through the estimate
\begin{equation}
 \norm{\xi^0}
 \le \norm{W^0-u_0}+\norm{u_0-u_h^0}
 \le Ch^2,   
\end{equation}
 which follows from~\eqref{eq:linear-W-solution} in the linear case
and~\eqref{eq:nonlinear-W-approx} in the nonlinear case.
In particular, Lemma~\ref{lem:local-projection} allows us to take
$u_h^0=\Pone u_0$. With this choice, the piecewise-global
projection $\Ph$ is needed only in the analysis.
\end{remark}

\begingroup
\setlength{\intextsep}{8pt}
\setlength{\textfloatsep}{10pt}

\section{Numerical experiments}
\label{sec:numerical}

We implement the second-order sdRKDG method with a $\mathbb P^1$
approximation to the solution and a $\mathbb P^0$ DG operator at
the inner stage. We consider uniform meshes of width $2\pi/N$
and alternating meshes with $h_{2j-1}=\pi/N$ and $h_{2j}=3\pi/N$
for $1\le j\le N/2$. In each test we set $u_h^0=\Ph u_0$, with $\Ph$
determined by the initial characteristic speed and the flux parameters.
We write $h_{\min}=\min_j h_j$ and denote the CFL upper bound
on the time step by $\tau_{\max}$. We take $\tau=T/N_t$ with
$N_t=\lceil T/\tau_{\max}\rceil$. The tables report the final-time
$L^2$ error $E_N$ and the order $\log_2(E_{N/2}/E_N)$.
The tabulated results are reproducible to the displayed precision
with analytic DG volume integrals and a 12-point Gauss--Legendre
rule on each cell for the $L^2$ error.

\subsection{Linear advection with variable coefficients}
\label{sec:num-linear}

We consider
\begin{equation}
 \begin{cases}
 u_t+\bigl((\frac{1}{2}+\sin x)u\bigr)_x=0,
   & x\in(0,2\pi),\quad 0<t\le T,\\
 u(x,0)=\sin x, & x\in(0,2\pi),
 \end{cases}
 \label{eq:num-linear-problem}
\end{equation}
with periodic boundary conditions. The exact solution satisfies
\begin{equation}
 u(X(t;\xi),t)=\frac{\sin\xi}{X_\xi(t;\xi)},
 \qquad X_t=\frac{1}{2}+\sin X,\quad X(0;\xi)=\xi.
 \label{eq:num-linear-characteristics}
\end{equation}
We take $T=0.5$ and
\begin{equation}
 \tau_{\max}=\frac{\mathrm{CFL}\,h_{\min}}
 {\max_x\left|\frac{1}{2}+\sin x\right|}
 =\frac{\mathrm{CFL}\,h_{\min}}{1.5}.
 \label{eq:num-linear-step}
\end{equation}
Table~\ref{tab:num-linear} shows convergence approaching second
order for all four flux pairs on both meshes, consistent with
Theorem~\ref{thm:linear-error}.
\begin{table}[!htb]
\centering
\caption{Variable-coefficient problem \eqref{eq:num-linear-problem}:
$L^2$ errors and orders at $T=0.5$.}
\label{tab:num-linear}
\setlength{\tabcolsep}{2pt}
\renewcommand{\arraystretch}{1.04}
\begin{tabular*}{\linewidth}{@{\extracolsep{\fill}}r*{4}{rr}@{}}
\toprule
$(\mu,\vartheta)$& \multicolumn{2}{c}{$(0.50,0.25)$}
& \multicolumn{2}{c}{$(0.75,0)$}
& \multicolumn{2}{c}{$(0.50,0)$}
& \multicolumn{2}{c}{$(0.10,0)$} \\
& \multicolumn{2}{c}{$\mathrm{CFL}=0.20$}
& \multicolumn{2}{c}{$\mathrm{CFL}=0.20$}
& \multicolumn{2}{c}{$\mathrm{CFL}=0.30$}
& \multicolumn{2}{c}{$\mathrm{CFL}=0.05$} \\
\cmidrule(lr){2-3}\cmidrule(lr){4-5}
\cmidrule(lr){6-7}\cmidrule(l){8-9}
$N$ & $L^2$ error & Order & $L^2$ error & Order
    & $L^2$ error & Order & $L^2$ error & Order \\
\midrule
\multicolumn{9}{c}{\textbf{Uniform mesh}} \\
\addlinespace[2pt]
80 & 1.668221e-03 & -- & 1.388241e-03 & -- & 1.609767e-03 & -- & 4.449104e-03 & -- \\
160 & 4.494865e-04 & 1.892 & 3.509416e-04 & 1.984 & 4.163214e-04 & 1.951 & 1.327855e-03 & 1.744 \\
320 & 1.192598e-04 & 1.914 & 8.859163e-05 & 1.986 & 1.065643e-04 & 1.966 & 3.725596e-04 & 1.834 \\
640 & 3.106867e-05 & 1.941 & 2.229240e-05 & 1.991 & 2.707147e-05 & 1.977 & 1.001990e-04 & 1.895 \\
1280 & 7.984596e-06 & 1.960 & 5.597781e-06 & 1.994 & 6.835971e-06 & 1.986 & 2.624566e-05 & 1.933 \\
\midrule
\multicolumn{9}{c}{\textbf{Alternating $1{:}3$ mesh}} \\
\addlinespace[2pt]
80 & 3.195409e-03 & -- & 3.064903e-03 & -- & 2.983751e-03 & -- & 5.885989e-03 & -- \\
160 & 8.555897e-04 & 1.901 & 8.089219e-04 & 1.922 & 7.832228e-04 & 1.930 & 1.743431e-03 & 1.755 \\
320 & 2.240082e-04 & 1.933 & 2.093568e-04 & 1.950 & 2.018492e-04 & 1.956 & 4.861645e-04 & 1.842 \\
640 & 5.787735e-05 & 1.952 & 5.364777e-05 & 1.964 & 5.159558e-05 & 1.968 & 1.304105e-04 & 1.898 \\
1280 & 1.477671e-05 & 1.970 & 1.361999e-05 & 1.978 & 1.307575e-05 & 1.980 & 3.409904e-05 & 1.935 \\
\bottomrule
\end{tabular*}
\end{table}

\subsection{Burgers' equation}
\label{sec:num-burgers}

We consider
\begin{equation}
 \begin{cases}
 u_t+\left(\frac{u^2}{2}\right)_x=0, & x\in(0,2\pi),\quad 0<t\le T,\\
 u(x,0)=\frac{1}{2}+\sin x, & x\in(0,2\pi),
 \end{cases}
 \label{eq:num-burgers-problem}
\end{equation}
with periodic boundary conditions. The exact solution satisfies
\begin{equation}
 u(x,t)=\frac{1}{2}+\sin\bigl(x-tu(x,t)\bigr),
 \label{eq:num-burgers-characteristics}
\end{equation}
which we solve by Newton iteration to evaluate the reference
solution. We take $T=0.5$, $(\mu,\vartheta)=(0.5,0.25)$, and
$\tau_{\max}=0.198 h_{\min}/1.5$, using the speed bound $1.5$ on
$[-0.5,1.5]$. Table~\ref{tab:num-burgers} shows
convergence approaching second order on both meshes, consistent
with Theorem~\ref{thm:nonlinear-error}.
\begin{table}[!htb]
\centering
\caption{Burgers' equation \eqref{eq:num-burgers-problem}:
$L^2$ errors and orders at $T=0.5$,
$(\mu,\vartheta)=(0.5,0.25)$.}
\label{tab:num-burgers}
\renewcommand{\arraystretch}{1.04}
\begin{tabular*}{0.86\linewidth}{@{\extracolsep{\fill}}r*{2}{rr}@{}}
\toprule
& \multicolumn{2}{c}{Uniform mesh}
& \multicolumn{2}{c}{Alternating $1{:}3$ mesh} \\
& \multicolumn{2}{c}{$\mathrm{CFL}=0.198$}
& \multicolumn{2}{c}{$\mathrm{CFL}=0.198$} \\
\cmidrule(lr){2-3}\cmidrule(l){4-5}
$N$ & $L^2$ error & Order & $L^2$ error & Order \\
\midrule
80 & 1.159632e-03 & -- & 2.102698e-03 & -- \\
160 & 3.055281e-04 & 1.924 & 5.540569e-04 & 1.924 \\
320 & 7.976232e-05 & 1.938 & 1.432487e-04 & 1.952 \\
640 & 2.055236e-05 & 1.956 & 3.675603e-05 & 1.962 \\
1280 & 5.246670e-06 & 1.970 & 9.340432e-06 & 1.976 \\
\bottomrule
\end{tabular*}
\end{table}

\subsection{Buckley--Leverett equation}
\label{sec:num-bl}

For $f(u)=u^2/\bigl(u^2+(1-u)^2\bigr)$, we consider
\begin{equation}
 \begin{cases}
 u_t+f(u)_x=0, & x\in(0,2\pi),\quad 0<t\le T,\\
 u(x,0)=\frac{1}{2}+\sin x, & x\in(0,2\pi),
 \end{cases}
 \label{eq:num-bl-problem}
\end{equation}
with periodic boundary conditions, $T=0.1$,
$(\mu,\vartheta)=(0.5,0.25)$, and $\tau_{\max}=0.20h_{\min}/2$.
The exact solution satisfies
\begin{equation}
 u(x,t)=\frac{1}{2}+\sin\xi,
 \qquad \xi+t f'\left(\frac{1}{2}+\sin\xi\right)=x,
 \label{eq:num-bl-characteristics}
\end{equation}
where $\xi$ is computed by safeguarded Newton iteration.
It can be verified that the characteristics do not intersect and the solution remains smooth up to $T = 0.1$.
Table~\ref{tab:num-bl} shows convergence approaching second order
on the finer grids, consistent with
Theorem~\ref{thm:nonlinear-error}.

\begin{table}[!htb]
\centering
\caption{Buckley--Leverett equation \eqref{eq:num-bl-problem}:
$L^2$ errors and orders at $T=0.1$,
$(\mu,\vartheta)=(0.5,0.25)$.}
\label{tab:num-bl}
\renewcommand{\arraystretch}{1.04}
\begin{tabular*}{0.86\linewidth}{@{\extracolsep{\fill}}r*{2}{rr}@{}}
\toprule
& \multicolumn{2}{c}{Uniform mesh}
& \multicolumn{2}{c}{Alternating $1{:}3$ mesh} \\
& \multicolumn{2}{c}{$\mathrm{CFL}=0.20$}
& \multicolumn{2}{c}{$\mathrm{CFL}=0.20$} \\
\cmidrule(lr){2-3}\cmidrule(l){4-5}
$N$ & $L^2$ error & Order & $L^2$ error & Order \\
\midrule
80 & 2.517646e-03 & -- & 4.617097e-03 & -- \\
160 & 5.856019e-04 & 2.104 & 1.216767e-03 & 1.924 \\
320 & 1.448456e-04 & 2.015 & 2.992969e-04 & 2.023 \\
640 & 3.606539e-05 & 2.006 & 7.813861e-05 & 1.937 \\
1280 & 9.016871e-06 & 2.000 & 2.012746e-05 & 1.957 \\
\bottomrule
\end{tabular*}
\end{table}

\endgroup

\section{Conclusions}
\label{sec:conclusion}

In this paper, we have established optimal $L^2$ error
estimates for the second-order sdRKDG method for one-dimensional
variable-coefficient linear advection and nonlinear scalar
conservation laws. For smooth periodic solutions on quasi-uniform
meshes, we have shown that reducing the polynomial degree of the
inner-stage DG operator from one to zero preserves the optimal
convergence order of $O(h^2+\tau^2)$ under a sufficiently small
hyperbolic CFL condition. The analysis permits finitely many
isolated zeros of the characteristic speed, with or without a
change of sign. Numerical experiments on uniform and nonuniform
meshes support the theoretical results.

The main analytical challenge arises from the interaction
between the stage-dependent spatial discretization and the
nonlinear volume flux. To address this challenge, we extend
the stage-matching construction of~\cite{Sun2025} to nonlinear
scalar conservation laws. The resulting reference approximation
eliminates the inner-stage mismatch exactly while preserving
the cancellation properties of the spatial projection.
Despite its nonlinear dependence on the exact solution, we
establish optimal approximation estimates for both the reference
error and its temporal increment by exploiting the time
independence of the spatial projection and estimating increments
of the numerical flux directly.

Future work includes extending the analysis to higher
polynomial degrees, higher-order Runge--Kutta time
discretizations, and multidimensional problems. Another
interesting direction is to consider time-dependent coefficients
with moving sonic points, for which the temporal variation of
the spatial projection would introduce additional difficulties.


\section*{Acknowledgments}

This work was supported in part by the National Science
Foundation under Grant No.~DMS-2208391. The authors thank
OpenAI for providing access to ChatGPT and Codex through
the ChatGPT for Academic Researchers program and Anthropic
for providing access to Claude through the Claude Team
plan for research labs.

\paragraph{Use of generative AI.}
Building on their own work on the variable-coefficient
linear problem and their preliminary estimates for the
nonlinear problem, the authors received substantial
assistance from OpenAI's GPT-5.6 Sol in developing the
nonlinear error analysis in Section~\ref{sec:nonlinear},
particularly in formulating the nonlinear stage-matching
approximation, establishing its well-definedness and
approximation properties, and identifying key cancellations.
OpenAI's GPT-6.2 Astra and GPT-6.3 Astra, together with
Anthropic's Claude Opus 5.5, were subsequently used to
help examine and refine the arguments. These generative AI tools were also used to assist with
literature review, manuscript preparation and revision,
and the development, execution, and checking of computer
code for the numerical experiments in
Section~\ref{sec:numerical}, including the generation
of tables. The authors directed and critically reviewed the
AI-assisted work, verified the mathematical proofs and
numerical results, and take full responsibility for
the content of the manuscript.

\appendix
\addtocontents{toc}{\protect\setcounter{tocdepth}{1}}
\section{Local numerical-flux estimates}
\label{app:flux}

\begin{proof}[Proof of Lemma~\ref{lem:flux}]
Let $I(p,q)$ be the closed interval with endpoints $p,q$, and put
$d=\max(|p-r|,|q-s|)$.  Each point of $I(p,q)$ is within distance $d$
of $I(r,s)$, and conversely.  Since $|f'|$ is Lipschitz on the fixed
state interval, comparison at maximizers proves
\eqref{eq:m-Lipschitz}.  The first two terms in~\eqref{eq:gllf} are
Lipschitz, and the identity
\begin{equation}
 m(p,q)(q-p)-m(r,s)(s-r)
 =m(p,q)\bigl((q-p)-(s-r)\bigr)
  +(m(p,q)-m(r,s))(s-r)
 \label{eq:flux-product-identity}
\end{equation}
proves the same property for the last term in~\eqref{eq:gllf}, since $m$ and the
states are bounded.

For \eqref{eq:flux-frozen-remainder}, write
$e^\pm=z^\pm-y^\pm$, $m_z=m(z^-,z^+)$, and $m_y=m(y^-,y^+)$.
Under the stated
$C_0h$ proximity to $c$,
\begin{equation}
 |f(z^\pm)-f(y^\pm)-f'(c)e^\pm|\le Ch|e^\pm|.
 \label{eq:flux-scalar-remainder}
\end{equation}
For the last term in~\eqref{eq:gllf}, we use the identity
\begin{equation}
 \begin{aligned}
 m_z[z]-m_y[y]-|f'(c)|[e]
 ={}&\bigl(m_z-|f'(c)|\bigr)[e]\\
    &+\bigl(m_z-m_y\bigr)[y].
 \end{aligned}
 \label{eq:wavespeed-jump-identity}
\end{equation}
Here $\bigl|m_z-|f'(c)|\bigr|\le Ch$, $|[y]|\le Ch$, and
$|m_z-m_y|\le C(|e^-|+|e^+|)$ by
\eqref{eq:m-Lipschitz}. Combining these estimates with the
weights $1/2+\vartheta$ and $1/2-\vartheta$ in~\eqref{eq:gllf}
gives~\eqref{eq:flux-frozen-remainder} without differentiating $m$.

Finally, testing~\eqref{eq:nonlinear-DG} with cell indicators gives
\begin{equation}
 \Fzero(z)=\Dh F,\qquad
 F_{j+\frac{1}{2}}=\widehat f\bigl(z^-_{j+\frac{1}{2}},z^+_{j+\frac{1}{2}}\bigr).
 \label{eq:nonlinear-average-identity}
\end{equation}
Applying~\eqref{eq:flux-difference} to the difference of the flux
vectors for $z$ and $y$ and using the Lipschitz continuity of
$\widehat f$ gives~\eqref{eq:Phi-trace}. The trace inverse estimate
in~\eqref{eq:inverse} gives~\eqref{eq:Phi-polynomial} whenever $z-y\in\Vh$.
\end{proof}


\end{document}